\documentclass[11pt, a4paper]{article}

\usepackage{array}
\newcolumntype{"}{@{\hskip\tabcolsep\vrule width 1pt\hskip\tabcolsep}}

\makeatother

\usepackage{epsfig}
\usepackage{subfigure}
\usepackage{amssymb}
\usepackage{amsthm}%% The amsthm package provides extended theorem environments
\usepackage{mathrsfs}
\usepackage{hhline}
\usepackage{longtable}
\usepackage{amsmath}
\usepackage{float}
\usepackage{multicol}
\usepackage{multirow}
\usepackage{cite}
\usepackage{enumerate}
\usepackage{xcolor}
\usepackage{caption}
\usepackage{tabu}
\usepackage{url}

\def\ms{\medskip}
\def\nt{\noindent}

\definecolor{vividviolet}{rgb}{0.62, 0.0, 1.0}

\def\rsq{\hspace*{\fill}$\Box$\medskip}

\newtheoremstyle{de}%name
  {10pt}          % space above
  {10pt}  % space below
  {\rm}  % bofy font
  {}%{\parindent}     % ident - empty=no indent,  \parindent= paragraph indent
  {\bf}  % thm head font
  {. }    % punctuation after thm head
  { }    % space after thm head: `` ``=normal \newline=linebreak
  {}     % thm head specification
\theoremstyle{de}

\newtheorem{example}{Example}[section]

\newtheorem{problem}{Problem}[section]
\newtheorem{question}{Question}[section]
\newtheoremstyle{theorem}%name
  {10pt}          % space above
  {10pt}  % space below
  {\it}  % bofy font
  {}%{\parindent}     % ident - empty=no indent,  \parindent= paragraph indent
  {\bf}  % thm head font
  {. }    % punctuation after thm head
  { }    % space after thm head: `` ``=normal \newline=linebreak
  {}     % thm head specification
\theoremstyle{theorem}
\newtheorem{theorem}{Theorem}[section]
\newtheorem{lemma}[theorem]{Lemma}%[section]

\newtheorem{corollary}[theorem]{Corollary}%[section]
\newtheorem{remark}{Remark}[section]

\newtheorem{conjecture}{Conjecture}[section]

\numberwithin{equation}{section}

\def\N{\mathbb{N}}
\def\a{\alpha}
\def\b{\beta}

\def\g{\gamma}
\def\th{\theta}
\graphicspath{%
    {converted_graphics/}% inserted by PCTeX
    {/}% inserted by PCTeX
}

\begingroup\makeatletter\ifx\SetFigFont\undefined%
\gdef\SetFigFont#1#2#3#4#5{%
  \reset@font\fontsize{#1}{#2pt}%
  \fontfamily{#3}\fontseries{#4}\fontshape{#5}%
  \selectfont}%
\fi\endgroup%

\usepackage[mathlines]{lineno}
\modulolinenumbers[2]
\newcommand*\patchAmsMathEnvironmentForLineno[1]{%
\expandafter\let\csname old#1\expandafter\endcsname\csname #1\endcsname  \expandafter\let\csname oldend#1\expandafter\endcsname\csname end#1\endcsname  \renewenvironment{#1}%
{\linenomath\csname old#1\endcsname}%
{\csname oldend#1\endcsname\endlinenomath}}%
\newcommand*\patchBothAmsMathEnvironmentsForLineno[1]{%
\patchAmsMathEnvironmentForLineno{#1}%
\patchAmsMathEnvironmentForLineno{#1*}}%
\AtBeginDocument{%
\patchBothAmsMathEnvironmentsForLineno{equation}%
\patchBothAmsMathEnvironmentsForLineno{align}%
\patchBothAmsMathEnvironmentsForLineno{flalign}%
\patchBothAmsMathEnvironmentsForLineno{alignat}%
\patchBothAmsMathEnvironmentsForLineno{gather}%
\patchBothAmsMathEnvironmentsForLineno{multline}%
}

\begin{document}
%\UseRawInputEncoding
\baselineskip18truept
\normalsize
\begin{center}
{\mathversion{bold}\Large \bf Cut-and-merge constructions for graphs with small local antimagic (total) chromatic number I: Even graphs}

\bigskip
{\large  Gee-Choon Lau}\\

\medskip

\emph{Independent Researcher }\\
\emph{85000, Johor, Malaysia.}\\
\emph{ORCID: https://orcid.org/0000-0002-9777-6571}\\
\emph{geeclau@yahoo.com}\\

\end{center}
\begin{abstract}
For a simple graph $G$, let $\chi_{la}(G)$ and $\chi_{lat}(G)$ denote the local antimagic chromatic number and the local antimagic total chromatic number of $G$, respectively. Motivated by recent path-merging constructions, we begin with disjoint copies of even-order paths equipped with a partial initial labeling and apply a systematic cut-and-merge method to construct infinite families of connected and disconnected graphs whose components are all Eulerian—including $(k+1)$-cyclic tripartite graphs, one-point unions of cycles, cactus graphs, and generalized bridge graphs—with $\chi_{lat}(G) = 3$ (and $\chi_{lat}(G) \le 3$ in the bipartite cases). As a by-product, for every tripartite graph $G$ obtained in our constructions, the join $G \vee K_1$ satisfies $\chi_{la}(G \vee K_1) = 4$, while deleting the edge $e$ of label~$1$ yields a graph $H = G - e$ with $\chi_{lat}(H) = 3$ and $\chi_{la}(H \vee K_1) = 4$.

\ms\noindent Keywords: Local antimagic (total) chromatic number, even graph, Eulerian graph, one-point union, cactus graph, generalized bridge graph, cut-and-merge \\

\end{abstract}

\section{Introduction}
Consider a graph $G=(V,E)$ of order $p$ and size $q$. In this paper, all graphs are simple and loopless. Let $h: V(G)\cup E(G) \to [1,p+q]$ be a bijective total labeling that induces a vertex labeling $w_h : V(G) \to \N$, where
$$w_h(u)=h(u) + \sum_{uv\in E(G)} h(uv)$$
and is called the {\it weight} of $u$ under $h$ for each vertex $u \in V(G)$. We say $h$ is a {\it local antimagic total labeling} of $G$ (and $G$ is {\it local antimagic total}) if $w_h(u)\ne w_h(v)$ for each $uv\in E(G)$. Clearly, $w_h$ corresponds to a proper vertex coloring of $G$ if each vertex $u$ is assigned the color $w_h(u)$. Let $w_h(G)$ (denoted $w(h)$ in~\cite{Lau+K+S}) be the number of distinct vertex weights of $G$ induced by $h$. We say $G$ admits a local antimagic total $w_h(G)$-coloring. The number
\[\min\{w_h(G) \mid h \mbox{ is a local antimagic total labeling of } G\}\]
is called the {\it local antimagic total chromatic number} of $G$, denoted $\chi_{lat}(G)$. Clearly, $\chi_{lat}(G)\ge \chi(G)$ (see~\cite{Lau+K+S}). 

\ms\nt This is a natural variation of the concept of {\it local antimagic labeling} and {\it local antimagic chromatic number} of $G$ introduced in~\cite{Arumugam} (also see~\cite{Bensmail}) as follows: 

\ms\nt A bijective labeling $f: E(G) \to [1,q]$ is a local antimagic labeling of $G$ if $f$ induces a vertex labeling $f^+: V(G) \to \N$ such that $f^+(u) \ne f^+(v)$ for every edge $uv$ of $G$, where $$f^+(u) = \sum_{ux\in E(G)} f(ux)$$ is called the induced vertex label of $u$ under $f$ and $G$ is local antimagic. Let $c_f(G)$ (denoted $c(f)$ in~\cite{LNS}) be the number of distinct induced vertex labels of $G$ under $f$. The local antimagic chromatic number of $G$ is $$\chi_{la}(G) = \min\{c_f(G) \mid f \mbox{ is a local antimagic labeling of } G\}.$$ If $f$ induces $c_f(G)$ distinct induced vertex labels, we say $G$ admits a local antimagic $c_f(G)$-coloring. When there is no ambiguity, we shall drop the subscripts $h$ and $f$. 

\ms\nt It is well known that determining $\chi(G)$, the chromatic number of a graph $G$, is NP-hard~\cite{Zukerman}. Thus, in general, it is also very difficult to determine $\chi_{lat}(G)$ and $\chi_{la}(G)$. Using the probabilistic method, Haslegrave~\cite{Haslegrave} proved that every connected graph except $K_2$ is local antimagic. Thus, every graph without a $K_2$ component is local antimagic. This allows Lau, Schaffer and Shiu~\cite{Lau+K+S} to prove the following theorem.

\begin{theorem}\cite[Theorem 2.1]{Lau+K+S} Every graph $G$ is local antimagic total. \end{theorem}

\nt The join of graphs $G$ and $H$, denoted $G\vee H$, is the graph with $V(G\vee H) = V(G) \cup V(H)$ and $E(G\vee H) = E(G)\cup E(H) \cup \{uv \mid u\in V(G), v\in V(H)\}$. A relationship between $\chi_{lat}(G)$ and $\chi_{la}(G\vee K_1)$ is then established in the next theorem. 

\begin{theorem}\cite[Theorem 2.3]{Lau+K+S}\label{thm-GVK1} Let $G$ be a graph of order $p\ge 2$ and size $q$ with $V(G) = \{v_i \mid 1\le i\le p\}$.
\begin{enumerate}[(a)]
\item $\chi(G) \le \chi_{lat}(G) \le \chi_{la}(G\vee K_1) -1$.
\item Suppose $h$ is a local antimagic total $\chi_{lat}(G)$-coloring. If $\sum^p_{i=1} h(v_i) \ne w_h(v_j)$, $1\le j\le p$, then $\chi_{la}(G \vee K_1) = \chi_{lat}(G)+1$. 
\end{enumerate}
\end{theorem}

\nt For $t\ge 2$, consider the following two conditions.
\begin{enumerate}[(i)]
\item $\chi_{lat}(G) = t$ and $h$ is a local antimagic total labeling of $G$ that induces a $t$-independent partition $\bigcup^t_{i=1} V_i$ of $V(G)$.
\item For each $x\in V_k, 1\le k\le t$, $\deg(x) = d_k$ satisfying $w_h(x) - d_a \ne w_h(y) - d_b$, where $x\in V_a$ and $y\in V_b$ for $1\le a < b\le t$,
\end{enumerate}

\nt The determination of the local antimagic chromatic number of $G$ with an edge deleted is also established.

\begin{theorem}\cite[Lemma 2.7]{Lau+K+S}\label{thm-G-e} Let $H$ be obtained from $G$ with an edge $e$ deleted. If $G$ satisfies conditions (i) and (ii) and $h(e)=1$, then $\chi(H) \le \chi_{lat}(H)\le t$. 
\end{theorem}

\ms\nt For integers $a < b$, let $[a,b]=\{a,a+1,\ldots,b\}$ be the set of consecutive integers from $a$ to $b$. The sequence of $n$ copies of an integer $a$ is denoted $a^{[n]}$ for $n \ge 2$. For graphs $G$ and $H$, $G + H$ denotes the disjoint union of $G$ and $H$, and $mG$ denotes the disjoint union of $m \ge 2$ copies of $G$. For $1 \le i \le m$, $m \ge 2$, denote by $C(n_1, n_2, \ldots, n_m)$ the one-point union of cycles $C_{n_i}$, $n_i \ge 3$, such that all vertices have degree $2$ except for one vertex of degree $2m$. In~\cite[Theorem 3.7]{Lau+K+S}, the authors proved that $\chi_{lat}(C_n) = 3$ for odd $n \ge 3$. Note that identifying a single vertex from each of several disjoint graphs is commonly known as \emph{graph amalgamation} (or one-point union; see, for example,~\cite{Lau+S}). 

\ms\nt Constructing infinite families of graphs with small local antimagic (total) chromatic number from disjoint paths has recently proved to be a powerful approach. In~\cite{Lau-BICA}, the author introduced an algorithmic method starting from $n \ge 2$ paths of odd order $p+2$ and merging their end-vertices (combined with an edge-swap operation) to construct infinitely many connected and disconnected tripartite graphs (with every  component being Eulerian) of even size with $\chi_{la}(G) = 3$. In the total labeling setting, the author~\cite[Theorem 2.3]{Lau-JCMCC} subsequently used a partial labeling on $k \ge 1$ disjoint copies of $P_{2n}$ and merged all their end-vertices into a single hub to establish the following result.

\begin{theorem}\label{thm-k-cyclic-connect} For each $k\ge 1$, there are infinitely many 1-connected $k$-cyclic tripartite graphs with local antimagic total chromatic number 3. \end{theorem} 

\nt Motivated by the path-merging framework in~\cite{Lau-BICA} and Theorem~\ref{thm-k-cyclic-connect}, this paper develops a more general \emph{cut-and-merge} method on $kP_{2n}$ ($k \ge 2, n \ge 2$) that subdivides selected internal vertices (when needed) and merges multiple vertex subsets into one or more hub vertices. Through this unified approach, we construct many infinite families of connected and disconnected even graphs (whose components are all Eulerian)—including $(k+1)$-cyclic tripartite graphs, (disconnected) one-point unions of cycles, cactus graphs, and generalized bridge graphs—having local antimagic total chromatic number $3$ (and at most $3$ in the bipartite cases). As an immediate consequence of Theorems~\ref{thm-GVK1}(b) and~\ref{thm-G-e}, for every tripartite graph $G$ constructed in this paper, its join $G\vee K_1$ satisfies $\chi_{la}(G\vee K_1) = 4$, and deleting the edge $e$ with label $1$ yields a graph $H = G-e$ with $\chi_{lat}(H) = 3$ and $\chi_{la}(H\vee K_1)=4$.

\ms\nt The proof of Theorem~\ref{thm-k-cyclic-connect} makes use of a partial labeling $h$ on $kP_{2n}$, $k\ge 1, n\ge 2$. Throughout this paper, this partial labeling is called the initial labeling $h$ as shown below with minor changes in notation.

\ms\nt Consider $kP_{2n}$. Let the vertex set and edge set of the $i$-th copy of $P_{2n}$ $(1\le i\le k)$ be $\{v_{i,j} \mid 0\le j\le 2n-1\}$ and $\{e_{i,j} = v_{i,j-1}v_{i,j} \mid 1\le j\le 2n-1\}$. Thus, $kP_{2n}$ has order $2nk$ and size $(2n-1)k$. Define a partial labeling $h : (V(kP_{2n}) \cup E(kP_{2n})) \setminus \{v_{i,0}, v_{i,2n-1} \mid 1\le i \le k\} \to [1, (4n-3)k]$ such that for $1\le i\le k$,
\begin{enumerate}[(a)]
\item $h(e_{i,2r-1}) = (r-1)k+i$ for $1\le r\le n$ so the set of edge labels is $[1, nk]$,
\item $h(e_{i,2r}) = (n+r-1)k+i$ for $1\le r\le n-1$ so the set of edge labels is $[nk+1, (2n-1)k]$,
\item $h(v_{i,2r-1}) = (4n-2r-1)k+1-2i$ for $1\le r\le n-1$ so the set of vertex labels is $\{(2n-1)k+1, (2n-1)k+3, \ldots, (4n-3)k-1\}$,
\item $h(v_{i,2r}) = (4n-2r-1)k+2-2i$ for $1\le r\le n-1$ so the set of vertex labels is $\{(2n-1)k+2, (2n-1)k+4, \ldots, (4n-3)k\}$.
\end{enumerate}
Since the set of edge labels is $[1, (2n-1)k]$ and the set of vertex labels is $[(2n-1)k+1, (4n-3)k]$, $h$ is a bijection. Moreover, for $1\le r\le n-1$, 

\begin{enumerate}[(1)]
\item $w_h(v_{i,2r-1}) = h(e_{i,2r-1}) + h(v_{i,2r-1}) + h(e_{i,2r}) = [(r-1)k+i] + [(4n-2r-1)k+1-2i] + [(n+r-1)k+i] = (5n-3)k+1=W_1$,
\item $w_h(v_{i,2r}) = h(e_{i,2r}) + h(v_{i,2r}) + h(e_{i,2r+1}) = [(n+r-1)k+i] + [(4n-2r-1)k+2-2i] + [rk+i] = (5n-2)k + 2=W_2$.
\end{enumerate} 

\begin{figure}[H]
\centerline{\epsfig{file=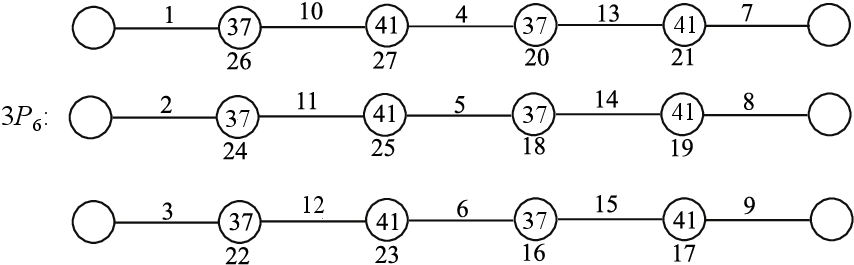, width=8cm}}
\caption{Graph $3P_6$ with the initial labeling $h$.}\label{fig:3P6}
\end{figure}

\nt In all figures throughout this paper, circled numbers at vertices denote induced vertex weights, while uncircled numbers denote the assigned vertex and edge labels.

\ms\nt For $d\ge 1, k\ge 3$, consider three arithmetic sequences of length $k\ge 3$ given by $A_{k} = \{a+(i-1)d \mid 1\le i\le k\}$, $B_{k} = \{b+(i-1)d \mid 1\le i\le k\}$, and $C_{k} = \{c+(i-1)d \mid 1\le i\le k\}$. We shall need the following two lemmas.

\begin{lemma}\label{lem-const} If $k=2t+1\ge 3$, then we can partition the terms of $A_{k}, B_{k}, C_{k}$ into $k$ triples, with all elements from distinct sequences, having a constant sum $a+b+c+3td$.
\end{lemma}

\begin{proof} Arrange all the $3k$ elements as in the two tables below. Every column corresponds to a required triple with constant sum $a+b+c+3td$.
\[\fontsize{9}{12}\selectfont
\begin{tabu}{|c|c|c|c|c|c|c|}\hline
a & a+2d & a+4d & \cdots & a+(2t-2)d & a+(2t)d   \\\hline
b+td & b+(t-1)d  & b+(t-2)d  & \cdots & b+d  & b \\\hline
c+(2t)d & c+(2t-1)d & c+(2t-2)d & \cdots & c+(t+1)d & c+td \\\hline
\end{tabu}\]

\[\fontsize{9}{12}\selectfont
\begin{tabu}{|c|c|c|c|c|c|c|}\hline
 a+d & a+3d & a+5d & \cdots & a+(2t-3)d & a+(2t-1)d  \\\hline
b+(2t)d & b+(2t-1)d & b+(2t-2)d & \cdots & b+(t+2)d & b+(t+1)d \\\hline
c+(t-1)d & c+(t-2)d & c+(t-3)d & \cdots & c+d & c \\\hline
\end{tabu}\]
\end{proof}

\begin{lemma}\label{lem-AS} If $k=2t+1\ge 3$, then we can partition the terms of $A_k, B_k$ into $k$ pairs of elements from distinct sequences with the $k$ pair sums forming an arithmetic sequence with common difference $d$ given by $\{a+b+td+(i-1)d\}^k_{i=1}$.
\end{lemma}

\begin{proof} Arrange all the $2k$ elements as in the table below. In row 2, the elements in the odd columns are $b+td, b+(t+1)d, b+(t+2)d, \ldots, b+(2t)d$ while the elements in the even columns are $b, b+d, b+2d, \ldots, b+(t-1)d$. In row 1, the elements in the odd columns are $a, a+d, a+2d, \ldots, a+td$ while the elements in the even columns are $a+(t+1)d, a+(t+2)d, a+(t+3)d, \ldots, a+(2t)d$. Thus, the column sums form an arithmetic sequence of length $k=2t+1$ with first term $a+b+td$ and common difference $d$, i.e., $\{a+b+td+(i-1)d\}^k_{i=1}$.
\[\fontsize{9}{12}\selectfont
\begin{tabu}{|c|c|c|c|c|c|c|c|c|c|c|}\hline
a & a+(t+1)d  & a+d & a+ (t+2)d  & \cdots & a+(2t-1)d & a+(t-1)d  & a+(2t)d  & a+td \\\hline
b+td & b & b+(t+1)d & b+d &  \cdots & b+(t-2)d & b+(2t-1)d & b+(t-1)d & b+(2t)d   \\\hline
\end{tabu}\]
\end{proof}

\section{Constructions of even graphs}

In this section, we always begin with $kP_{2n}$ that has the initial labeling $h$ given in Section~1, for $k,n$ specified under each theorem. We shall construct infinite families of tripartite graphs with local antimagic total chromatic number 3. As a by-product, we also get infinite families of 4-partite graphs with local antimagic chromatic number 4 correspondingly.

\begin{theorem}\label{thm-G(k,n)}
For integers $k = 4t + 2 \ge 6$ and $n \ge 2$, there exists a non-empty family $\mathcal{G}(k, n)$ of tripartite graphs of order $(4n - 3)(2t + 1)$ and size $2(2n - 1)(2t + 1)$, each having $c$ components ($1 \le c \le t + 1$), $4(n - 1)(2t + 1)$ vertices of degree $2$, and $2t + 1$ vertices of degree $4$, such that $\chi_{lat}(G) = 3$ for every $G \in \mathcal{G}(k, n)$.
\end{theorem}

\begin{proof} Suppose $k=4t+2\ge 6$ and $n\ge 2$. Consider the $kP_{2n}$ with the initial labeling $h$ using integers in $[1,(4n-3)(4t+2)]$. Since $\{h(e_{i,1}) \mid 1\le i\le 2t+1\} = [1,2t+1]$ and $\{h(e_{i,1}) \mid 2t+2 \le i \le 4t+2\} = [2t+2,4t+2]$, by Lemma~\ref{lem-AS}, we can merge vertices in $\{v_{i,0}, v_{3t+1+i,0} \mid 1\le i\le t+1\}$ to get $t+1$ new vertices denoted $v_i, 1\le i\le t+1$, and in $\{v_{t+1+i,0}, v_{2t+1+i,0} \mid 1\le i\le t\}$ to get $t$ new vertices denoted $v_{t+1+i}, 1\le i\le t$, of degree 2. Thus, $v_i$ is incident to two edges with edge-label sum $3t+1+2i$ for $1\le i\le t+1$, and $3t+2+2i$ for $t+2\le i\le 2t+1$, forming an arithmetic sequence with first term $3t+3$ and common difference~$1$.  

\ms\nt Now, merge the vertices in $\{v_{i,2n-1}, v_{k+1-i, 2n-1} \mid 1\le i\le 2t+1\}$ to get $2t+1$ new vertices, denoted $y_i$ $(1\le i\le 2t+1)$, with incident edge-label sum $(2n-1)k+1$. If $t\ge 2$ is even, we have $t/2$ copies of $C_{8n-4}$ with vertices $v_i, v_{t+2-i}, y_i, y_{t+2-i}$ for $i\in [1,t/2]$, another $t/2$ copies of $C_{8n-4}$ with vertices $v_{t+1+i}, v_{2t+2-i},  y_{t+1+i}, y_{2t+2-i}$ for $i\in [1,t/2]$, and a copy of $C_{4n-2}$ with vertices $v_{t/2+1}, y_{t/2+1}$, respectively. Similarly, if $t\ge 1$ is odd, we have $(t+1)/2$ copies of $C_{8n-4}$ with vertices $v_i, v_{t+i}, y_i, y_{t+i}$ for $i\in [1,(t+1)/2]$, another $(t-1)/2$ copies of $C_{8n-4}$ with vertices $v_{t+1+i}, v_{2t+2-i}, y_{t+1+i}, y_{2t+2-i}$ for $i\in [1,(t-1)/2]$, and a copy of $C_{4n-2}$ with vertices $v_{3(t+1)/2}, y_{3(t+1)/2}$, respectively. Note that for $k=6$, i.e., $t=1$, the $(t-1)/2$ copies of $C_{8n-4}$ do not exist. 

\ms\nt Next, merge every vertex in $\{v_i \mid 1\le i\le 2t+1\}$ with exactly one vertex in $\{y_{i'} \mid 1\le i'\le 2t+1\}$ bijectively to get $2t+1$ vertices of degree 4, denoted $z_i, 1\le i\le 2t+1$, having incident edge-label sum $(2n-1)k+1+(3t+2+i) =(2n-1)k+3t+3+i, 1\le i\le 2t+1$. Finally, define $h(z_i) = (4n-3)(4t+2)+2t+2-i$, $1\le i\le 2t+1$. Let $\mathcal G(k,n)$ be the family of all non-isomorphic graphs obtained in this manner. Thus, every $G\in \mathcal G(k,n)$ admits a local antimagic total 3-coloring with $w(z_i) = [(2n-1)k+3t+3+i] + [(4n-3)(4t+2)+2t+2-i] = (6n-4)k+\frac{5}{4}(k+2) = \frac{24nk-11k+10}{4}$ and every two adjacent degree 2 vertices have weights $W_1$ and $W_2$ respectively. 

\ms\nt Suppose a graph $G \in \mathcal{G}(k, n)$ is bipartite with bipartition $(U, W)$. Before merging $\{v_i \mid 1 \le i \le 2t+1\}$ with $\{y_{i'} \mid 1 \le i' \le 2t+1\}$ to form the degree-$4$ vertices $z_1, \dots, z_{2t+1}$, recall that the intermediate graph consists of $t$ copies of $C_{8n-4}$ and one copy of $C_{4n-2}$. Along each of these cycles, the $v$-vertices and $y$-vertices alternate at odd distance $2n-1$. Consequently, in any proper $2$-coloring $(U, W)$ of $G$:
\begin{enumerate}[(i)]
    \item In each copy of $C_{8n-4}$, both $v$-vertices must belong to the same partite set, while both $y$-vertices belong to the opposite partite set.
    \item In the unique copy of $C_{4n-2}$, its single $v$-vertex and single $y$-vertex must belong to opposite partite sets. Without loss of generality, assume that its $v$-vertex lies in $U$ and its $y$-vertex lies in $W$.
\end{enumerate}
Now, let $a$ be the number of $C_{8n-4}$ copies whose two $v$-vertices lie in $U$ (so their two $y$-vertices lie in $W$), and let $b = t - a$ be the number of $C_{8n-4}$ copies whose two $v$-vertices lie in $W$ (so their two $y$-vertices lie in $U$). Counting the $v$-vertices and $y$-vertices in each partite set separately (noting that the $v$-vertex of $C_{4n-2}$ contributes $1$ to $U$ while its $y$-vertex contributes $1$ to $W$) yields:
\begin{align*}
    |\{v_1, \dots, v_{2t+1}\} \cap U| &= 2a + 1, & |\{y_1, \dots, y_{2t+1}\} \cap U| &= 2b, \\
    |\{v_1, \dots, v_{2t+1}\} \cap W| &= 2b, & |\{y_1, \dots, y_{2t+1}\} \cap W| &= 2a + 1,
\end{align*}
which accounts for all $2(a+b)+1 = 2t+1$ vertices of each type.

\ms\nt However, each vertex $z_i$ ($1 \le i \le 2t+1$) is obtained by bijectively merging one $v$-vertex with one $y$-vertex, so every $z_i \in U$ requires one $v$-vertex in $U$ and one $y$-vertex in $U$ (and similarly, every $z_i \in W$ requires one $v$-vertex in $W$ and one $y$-vertex in $W$). This implies that $|\{v_1, \dots, v_{2t+1}\} \cap U| = |\{y_1, \dots, y_{2t+1}\} \cap U|$ (and $|\{v_1, \dots, v_{2t+1}\} \cap W| = |\{y_1, \dots, y_{2t+1}\} \cap W|$), which gives
\[
    2a + 1 = 2b,
\]
a contradiction.   Therefore, $G$ is non-bipartite, so $3 \le \chi(G) \le \chi_{lat}(G) \le 3$. Hence, every $G \in \mathcal{G}(k, n)$ is tripartite with $\chi_{lat}(G) = 3$. The theorem holds.
\end{proof}

\begin{example} Consider $k=6, n=2$. The only copy of $C_{12}$ and $C_6$ with the initial labeling $h$ is given in Figure~\ref{fig:C12C6}. There are only two graphs in $\mathcal G(6,2)$ up to isomorphism as shown in Figure~\ref{fig:G(6,2)DC}. 
\begin{figure}[H]
\centerline{\epsfig{file=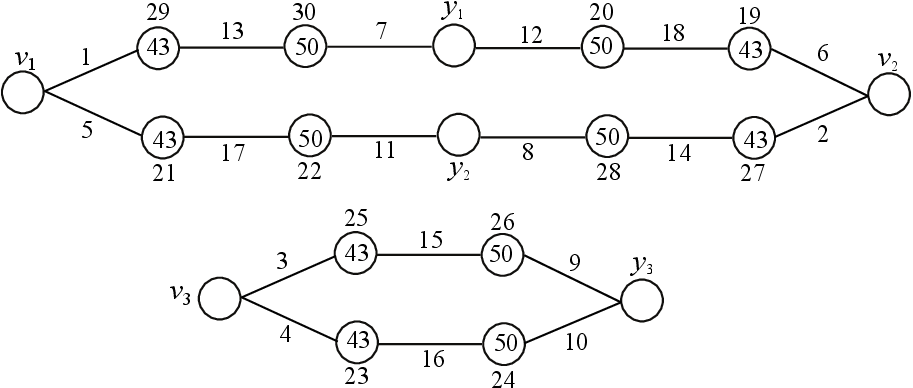, width=8cm}}
\caption{Graphs $C_{12}$ and $C_6$ with the given initial labeling $h$.}\label{fig:C12C6}
\end{figure}
\begin{figure}[H]
\centerline{\epsfig{file=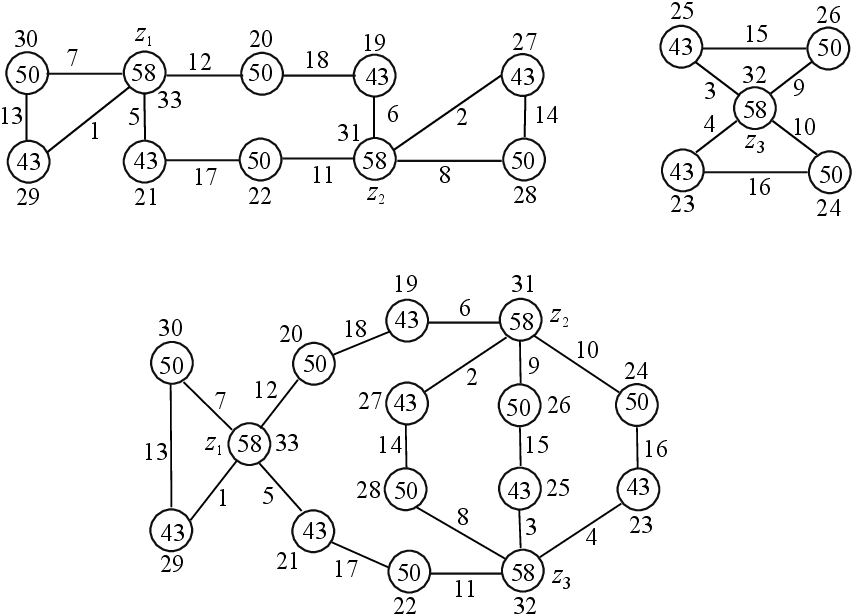, width=8cm}}
\caption{The only  two graphs in $\mathcal G(6,2)$.}\label{fig:G(6,2)DC}
\end{figure}
\rsq
\end{example}

\begin{theorem}\label{thm-G(k,n;m,s)}
For integers $k \geq 2$, $n \geq 3$, and any positive integers $m, s$ with $k = ms$ (where $m \geq 2$ if $n = 3$), there exists a non-empty family $\mathcal{G}(k, n; m, s)$ of graphs of order $2k(n-1)$ and size $(2n-1)k$, each having $c$ components ($1 \leq c \leq m$), $2k(n-1) - m$ vertices of degree $2$, and $m$ vertices of degree $2s+2$, such that $2 \le \chi_{lat}(G) \le 3$ for every $G \in \mathcal{G}(k, n; m, s)$. Moreover, $\chi_{lat}(G) = 3$ whenever $k$ is odd or $G$ is non-bipartite. In particular, whenever $k$ is odd and $G$ is connected, $G$ is a $(k+1)$-cyclic tripartite graph with $\chi_{lat}(G) = 3$.
\end{theorem}

\begin{proof}
\ms\nt Consider $kP_{2n}$ ($k \ge 2$, $n \ge 3$) with the partial labeling $h$. For each $i \in [1, k]$, merge vertices $v_{i,0}$ and $v_{k+1-i, 2n-1}$ into a new unlabeled vertex, denoted $u_i$, whose incident edge labels sum to $i + [(n-1)k + k + 1 - i] = nk + 1$.

\ms\nt If $k$ is odd, we obtain $\frac{k-1}{2}$ cycles of order $4n-2$, denoted $C_i(4n-2)$, each containing two unlabeled vertices $u_i$ and $u_{k+1-i}$ for $1 \le i \le \frac{k-1}{2}$, together with one cycle of order $2n-1$, denoted $C_{\frac{k+1}{2}}(2n-1)$, containing a single unlabeled vertex $u_{\frac{k+1}{2}}$. If $k$ is even, we obtain $\frac{k}{2}$ cycles of order $4n-2$, denoted $C_i(4n-2)$, each containing two unlabeled vertices $u_i$ and $u_{k+1-i}$ for $1 \le i \le \frac{k}{2}$. In either case, there are $k$ unlabeled vertices $u_1, u_2, \dots, u_k$ and  $k(2n-2)$ labeled vertices in this collection of cycles, all having degree $2$.

\ms\nt Let $k = ms$ for positive integers $m$ and $s$ (with $m \ge 2$ if $n = 3$). We partition $\{u_i \mid 1 \le i \le k\}$ into $m$ blocks $B_1, B_2, \dots, B_m$ of size $s$ each and choose $m$ distinct degree-$2$ vertices $v_1, v_2, \dots, v_m$ from $\{v_{i, 2r-1} \mid 1 \le i \le k,\ 2 \le r \le n-1\}$, all of which have weight $W_1$ under $h$ and are non-adjacent to every $u_1, \dots, u_k$, such that if $v_{\a}$ ($1 \le \a \le m$) and any vertex $u_i \in B_{\a}$ belong to the same cycle, then $d(v_\a, u_i) \ge 3$.

\ms\nt For each $1 \le \a \le m$, merge all $s$ vertices in $B_{\a}$ with $v_{\a}$ into a single vertex $z_{\a}$ retaining the vertex label $h(v_{\a})$. By the distance condition, the resulting graph $G$ is simple. Moreover, $G$ has order $k(2n-1) - k = 2k(n-1)$, size $(2n-1)k$, $c$ components ($1 \le c \le m$), $2k(n-1) - m$ vertices of degree $2$, and $m$ vertices $z_1, \dots, z_m$ of degree $2s+2$. When $c=1$, the cyclomatic number of $G$ is $(2n-1)k - 2k(n-1) + 1 = k + 1$, so $G$ is $(k+1)$-cyclic. Let $\mathcal{G}(k, n; m, s)$ be the family of all non-isomorphic graphs obtained in this manner.

\ms\nt We now show that such a graph always exists: %by showing that the distance condition of $d(v_\a, u_i)\ge 3$ always hold for $1\le \a\le m, 1\le i\le k$.
\begin{enumerate}[(a)]
    \item If $n \ge 4$, take any partition $B_1, \dots, B_m$ of $\{u_1, \dots, u_k\}$ into $m$ blocks of size $s$. The subset $\{v_{i, 2r-1} \mid 1 \le i \le k,\ 2 \le r \le n-2\}$ contains $(n-3)k \ge k \ge m$ vertices of weight $W_1$, each at distance at least $3$ from every unlabeled vertex, so choosing any $m$ of them satisfies the distance condition. Note that if $u_i$ but not $u_{k+1-i}$ is in $B_\a$ for an $\a\in [1,m]$, then we may let $v_{i,2n-3} = v_\a$.
    \item If $n = 3$, consider the $k$ vertices $S = \{v_{i,3} \mid 1 \le i \le k\}$ of weight $W_1$.   For each $1 \le i \le k$, $d(v_{i,3}, u_i) =3$ but $d(v_{i,3}, u_{k+1-i})=2$. Therefore, $m=1$ implies that $G$ has multiple edges. Thus, $m\ge 2$. 
    \begin{enumerate}[(i)]
        \item Suppose $k \ge 2$ is even. Since $m \ge 2$, we have $s = \frac{k}{m} \le \frac{k}{2}$. Listing the unlabeled vertices in the order $u_1, u_2, \dots, u_{\frac{k}{2}}, u_k, u_{k-1}, \dots, u_{\frac{k}{2}+1}$ and partitioning them into $m$ consecutive blocks $B_1, \dots, B_m$ of size $s$ ensures that no block contains both $u_i$ and $u_{k+1-i}$ ($1 \le i \le \frac{k}{2}$). For each $1 \le \a \le m$, pick any $u_{i_{\a}} \in B_{\a}$ and set $v_{\a} = v_{i_{\a}, 3}$; since $u_{k+1-i_{\a}} \notin B_{\a}$, the distance condition is satisfied.
        \item  Suppose $k \ge 3$ is odd. Since $k = ms$ is odd and $m \ge 2$, both $m \ge 3$ and $s \ge 1$ are odd, and $s = \frac{k}{m} \le \frac{k}{3} \le \frac{k-1}{2}$. Listing the unlabeled vertices in the order $u_1, u_2, \dots, u_{\frac{k-1}{2}}, u_{\frac{k+1}{2}}, u_k, u_{k-1}, \dots, u_{\frac{k+3}{2}}$ and partitioning them into $m$ consecutive blocks $B_1, \dots, B_m$ of size $s$ ensures that no block contains both $u_i$ and $u_{k+1-i}$ ($1 \le i \le \frac{k-1}{2}$). If $s \ge 3$, each $B_{\a}$ contains at least one vertex $u_{i_{\a}}$ with $i_{\a} \ne \frac{k+1}{2}$; setting $v_{\a} = v_{i_{\a}, 3}$ satisfies the distance condition since $d(v_{i_{\a}, 3}, u_{i_{\a}}) = 3$ and $u_{k+1-i_{\a}} \notin B_{\a}$. If $s = 1$ (so $m = k$ and $B_{\a} = \{u_{\a}\}$ for $1 \le \a \le k$), set $v_1 = v_{\frac{k+1}{2}, 3}$, $v_{\frac{k+1}{2}} = v_{1,3}$, and $v_{\a} = v_{\a, 3}$ for all $\a \notin \{1, \frac{k+1}{2}\}$; then $v_1$ and $v_{\frac{k+1}{2}}$ lie in different cycles from $u_1$ and $u_{\frac{k+1}{2}}$ respectively, while $d(v_{\a}, u_{\a}) = 3$ for every remaining $\a$, so the distance condition holds.
    \end{enumerate}
\end{enumerate}

\ms\nt Under the induced total labeling (still denoted $h$), every degree $2$ vertex retains its weight $W_1 = (5n-3)k + 1$ or $W_2 = (5n-2)k + 2$, whereas each vertex $z_{\a}$ ($1 \le \a \le m$) has weight
\[
w(z_{\a}) = s(nk + 1) + W_1 = s(nk + 1) + (5n-3)k + 1 = W_3.
\]
Clearly, $W_1 < W_2 < W_3$. Since every $v_{\a}$ was chosen from $\{v_{i, 2r-1} \mid 1 \le i \le k,\ 2 \le r \le n-1\}$, each $v_{\a}$ originally had weight $W_1$, was adjacent only to vertices of weight $W_2$, and was non-adjacent to every $u_1, \dots, u_k$. Consequently, no two vertices in $\{z_1, \dots, z_m\}$ are adjacent in $G$. Thus, $h$ induces a proper vertex $3$-coloring of $G$, giving $\chi(G) \le \chi_{lat}(G) \le 3$.

\ms\nt Finally, if $k$ is odd, then the $2n - 1$ edges of $C_{\frac{k+1}{2}}(2n - 1)$ form a closed walk of odd length $2n - 1$ in $G$ (which decomposes into either a single odd cycle $C_{2n-1}$, or an odd cycle $C_{2r-1}$ and an even cycle $C_{2n-2r}$ when $u_{\frac{k+1}{2}}$ and an anchor vertex on $C_{\frac{k+1}{2}}(2n-1)$ belong to the same block $B_\alpha$), so $G$ contains an odd cycle and satisfies $3 \le \chi(G) \le \chi_{lat}(G) \le 3$. Similarly, if $k$ is even and $G$ is non-bipartite, then $3 \le \chi(G) \le \chi_{lat}(G) \le 3$. Otherwise, $k$ is even, $G$ is bipartite, and $2 \le \chi_{lat}(G) \le 3$. The theorem holds.
%
%
%\ms\nt Finally, if $k$ is odd, then $C_{\frac{k+1}{2}}(2n-1)$ either remains an odd cycle of length $2n-1$ in $G$ (if no $v_\alpha$ lies on it) or is split into an odd cycle $C_{2r-1}$ and an even cycle $C_{2n-2r}$ (if some $v_\alpha$ lies on it); hence $G$ is non-bipartite and $3 \le \chi(G) \le \chi_{lat}(G) \le 3$. Similarly, if $k$ is even and $G$ is non-bipartite, then $3 \le \chi(G) \le \chi_{lat}(G) \le 3$. Otherwise, $k$ is even, $G$ is bipartite, and $2 \le \chi_{lat}(G) \le 3$. The theorem holds.
%
%\ms\nt Finally, we verify that $G$ is non-bipartite. If some $v_{\a}$ belongs to the same cycle as an unlabeled vertex in $B_{\a}$, merging them splits that cycle into an odd cycle $C_{2r-1}$ and an even cycle $C_{2n-2r}$. Otherwise, if $k$ is odd, $C_{\frac{k+1}{2}}(2n-1)$ remains an odd cycle of length $2n-1$ in $G$; if $k$ is even, any cycle in $G$ formed by identifying vertices across multiple $C_i(4n-2)$ cycles consists of segments of odd length $2n-1$ (between $u_i$ and $u_{k+1-i}$) alternating with segments of even length (between vertices of weight $W_1$), and since the parity alternates around the cycle, its total length is odd. Hence, $G$ contains an odd cycle. Therefore, $3 \le \chi(G) \le \chi_{lat}(G) \le 3$. The theorem holds.
\end{proof}

\begin{remark} Different collections of $B_\a, 1\le \a\le m$ may correspond to isomorphic graphs. Moreover, if a graph in $\mathcal G(k,n; m,s)$ is disconnected, then some or all of the components may be isomorphic.
\end{remark}

\begin{example} Suppose $k=3, n=3$. We must have $(m,s) = (3,1)$. The graphs $C_1(10), C_2(5)$ with the initial labeling and the only graph in $\mathcal G(3,3; 3,1)$ with the local antimagic total 3-coloring given in the proof are shown in Figures~\ref{fig:C1(10)C2(5)} and~\ref{fig:G1(3331)}, respectively.  The case $(m,s)= (1,3)$ has no solution since it is excluded under Theorem~\ref{thm-G(k,n;m,s)}. 

%\vspace{-0.8cm}
\begin{figure}[H]
\centerline{\epsfig{file=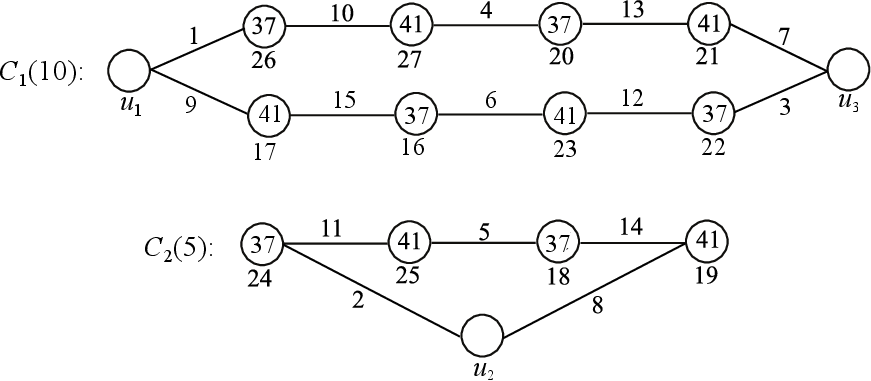, width=8cm}}
\caption{Graphs $C_1(10) + C_2(5)$ with the initial labeling $h$.}\label{fig:C1(10)C2(5)}
\end{figure}

\begin{figure}[H]
\centerline{\epsfig{file=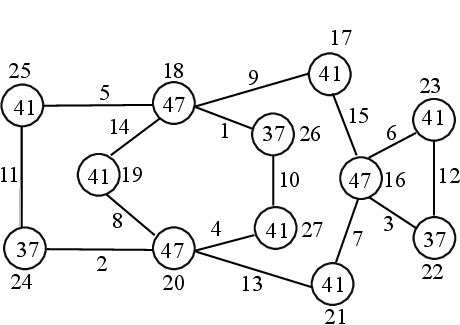, width=5cm}}
\caption{The unique graph in $\mathcal G(3,3; 3, 1)$. Vertices in $\{u_1, v_{2,3}\}$, $\{u_2,v_{1,3}\}$ and $\{u_3,v_{3,3}\}$ are merged.}\label{fig:G1(3331)}
\end{figure}

\nt Suppose $k=4, n= 6$. We can have $(m,s) = (4,1), (1,4), (2,2)$. One connected and one disconnected graph in $\mathcal G(4,6; 4,1)$ are given in Figures~\ref{fig:G(4_6_4_1)_C} and~\ref{fig:G(4_6_4_1)_D}, respectively.  The cases $(m,s) = (1,4)$ and $(2,2)$ are covered by Corollary~\ref{cor-ks-even}.
%The cases $(m,s) = (1,4)$ and $(2,2)$ are in Corollaries~\ref{cor-ms=1k} and~\ref{cor-ks-even}.
\begin{figure}[H]
\centerline{\epsfig{file=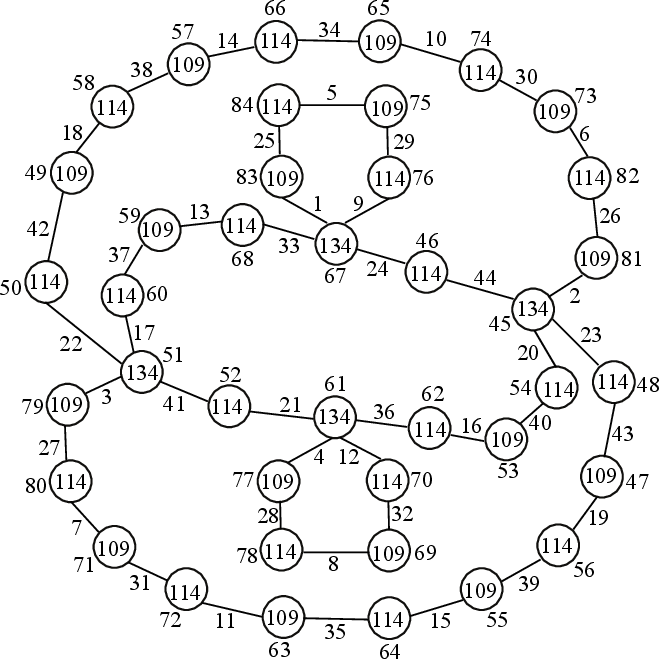, width=7cm}}
\caption{A connected graph in $\mathcal G(4,6;4,1)$. Vertices in $\{u_\a, v_{\a,5} \mid \a \in\{1, 4\}\}$, $\{u_2, v_{4,9}\}$ and $\{u_3, v_{1,9}\}$ are merged.}\label{fig:G(4_6_4_1)_C}
\end{figure}

\begin{figure}[H]
\centerline{\epsfig{file=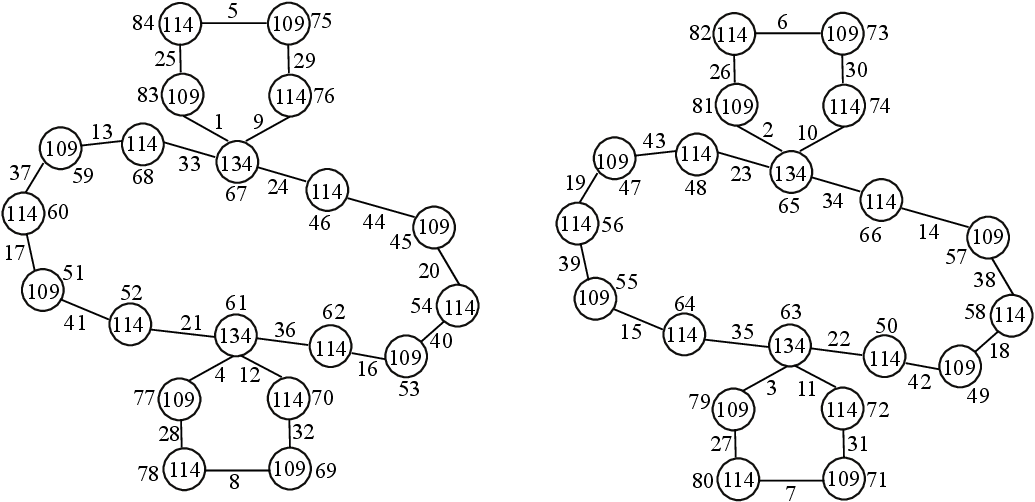, width=10.5cm}}
\caption{A disconnected graph in $\mathcal G(4,6;4,1)$. Vertices in $\{u_\a, v_{\a,5} \mid 1\le \a \le 4\}$ are merged.}\label{fig:G(4_6_4_1)_D}
\end{figure}
\rsq
\end{example}

\begin{corollary}\label{cor-ms=1k}
For $n \ge 4$, odd $k \ge 3$, and $r \in [2, n - 2]$, $\chi_{lat}\bigl(C(2r - 1, 2n - 2r, (2n - 1)^{[k-1]})\bigr) = 3$.
\end{corollary}

\begin{proof}
Consider $G \in \mathcal{G}(k, n; m, s)$ for $m = 1$ and $s = k \ge 3$ odd, which is obtained from $C_i(4n - 2)$ ($1 \le i \le \frac{k-1}{2}$) and $C_{\frac{k+1}{2}}(2n - 1)$. Merging all $k$ unlabeled vertices to $v_{1, 2r-1}$ of $C_1(4n - 2)$ for $r \in [2, n - 2]$ turns $C_1(4n - 2)$ into $C(2r - 1, 2n - 2r, 2n - 1)$, turns every $C_i(4n - 2)$ ($2 \le i \le \frac{k-1}{2}$) into $C((2n - 1)^{[2]})$, and leaves $C_{\frac{k+1}{2}}(2n - 1)$ unchanged. This yields the graph $C(2r - 1, 2n - 2r, (2n - 1)^{[k-1]})$.
\end{proof}

\begin{example}
Consider $k = 3$, $n = 4$, and $r = 2$ (so $m = 1$ and $s = 3$). We get the graph $C(3, 4, 7^{[2]})$ with a local antimagic total $3$-coloring as shown in Figure~\ref{fig:C(3477)}.
\begin{figure}[H]
\centerline{\epsfig{file=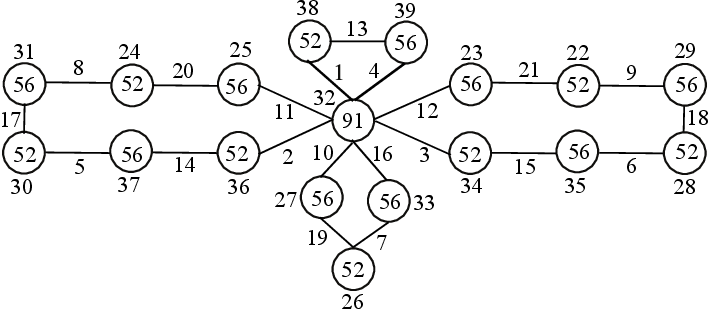, width=8cm}}
\caption{Graph $C(3, 4, 7^{[2]})$ with a local antimagic total $3$-coloring.}\label{fig:C(3477)}
\end{figure}
\rsq
\end{example}

\ms\nt The case where $k$ is even is covered by the next corollary when $k = s$.

\begin{corollary}\label{cor-ks-even}
For $n \ge 4$, even $k, s \ge 2$ with $m = \frac{k}{s}$, and any integers $r_1, r_2, \ldots, r_m \in [2, n - 2]$,
\[
\chi_{lat}\left(\sum_{\a=1}^{m} C\big(2r_\a - 1, 2n - 2r_\a, (2n - 1)^{[s-1]}\big)\right) = 3.
\]
\end{corollary}

\begin{proof}
Consider $G \in \mathcal{G}(k, n; m, s)$ where $k, s \ge 2$ are both even, obtained from $C_i(4n - 2)$ for $1 \le i \le \frac{k}{2}$. For each $1 \le \a \le m$, let $B_\a = \{u_{(\a-1)\frac{s}{2}+\b}, u_{k+1-(\a-1)\frac{s}{2}-\b} \mid 1 \le \b \le \frac{s}{2}\}$, and merge all vertices in $B_\a$ with $v_{(\a-1)\frac{s}{2}+1, 2r_\a - 1}$ of $C_{(\a-1)\frac{s}{2}+1}(4n - 2)$. Then each $C_{(\a-1)\frac{s}{2}+1}(4n - 2)$ becomes $C(2r_\a - 1, 2n - 2r_\a, 2n - 1)$, while each of the remaining $\frac{s}{2} - 1$ copies of $C_{4n-2}$ corresponding to $B_\a$ becomes $C((2n - 1)^{[2]})$. This yields the graph $\sum_{\a=1}^{m} C\big(2r_\a - 1, 2n - 2r_\a, (2n - 1)^{[s-1]}\big)$.
\end{proof}

\begin{example}
Consider $k = 4$, $n = 5$, $m=s=2$ and $r_1=2, r_2=3$. We get the graph $C(3, 6, 9)+C(5,4,9)$ with a local antimagic total $3$-coloring as shown in Figure~\ref{fig:C(369)C(549)}.
\begin{figure}[H]
\centerline{\epsfig{file=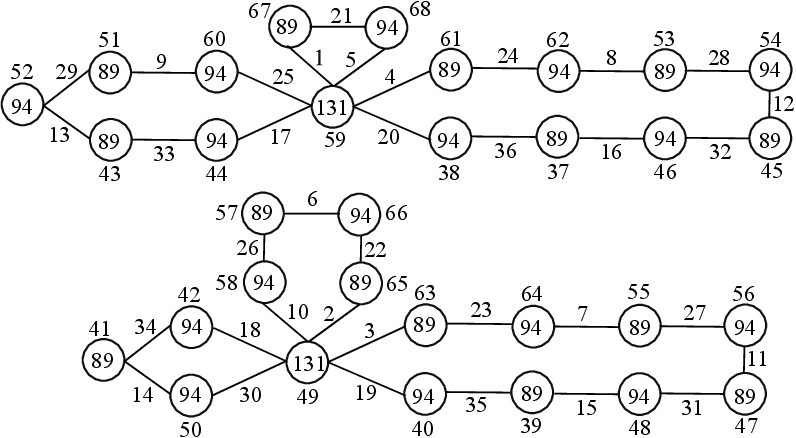, width=8cm}}
\caption{Graph $C(3, 6, 9)+C(5,4,9)$ with a local antimagic total $3$-coloring.}\label{fig:C(369)C(549)}
\end{figure}
\rsq
\end{example}

\nt Recall that a \emph{cactus graph} is a connected graph in which any two cycles have at most one vertex in common (equivalently, every edge lies in at most one cycle). Note that a one-point union of cycles is also a cactus graph. The following corollary gives a family of disjoint union of cactus graphs in which at most one component is a one-point union of (two) cycles.

\begin{corollary}\label{cor-cactus}
For integers $n \ge 3$, $k \ge 2$, and any integers $r_1, r_2, \ldots, r_k \in [2, n - 1]$, there exists a $\lceil \frac{k}{2} \rceil$-component tripartite graph $G$ of order $2k(n - 1)$ and size $(2n - 1)k$ with $\chi_{lat}(G) = 3$ such that:
\begin{enumerate}[(a)]
\item if $k$ is even, then every component of $G$ is a cactus of $3$ cycles (two odd and one even);
\item if $k \ge 3$ is odd, then $\frac{k-1}{2}$ components of $G$ are cacti of $3$ cycles (two odd and one even) and one component is a cactus of $2$ cycles (one odd and one even).
\end{enumerate}
\end{corollary}

\begin{proof}
Consider $G \in \mathcal{G}(k, n; k, 1)$ (so $m = k$ and $s = 1$) with $n \ge 3$. For each $1 \le i \le k$, take $B_i = \{u_i\}$, let $w_i = v_{i, 2r_i - 1}$ with $r_i \in [2, n - 1]$, and merge $u_i$ with $w_i$ into a single vertex $z_i$. Since $d(w_i, u_i) = 2r_i - 1 \ge 3$ for every $1 \le i \le k$, the distance condition of Theorem~\ref{thm-G(k,n;m,s)} is satisfied.

\begin{example}
Consider $k = m=3$, $n = 4$ so $r_1=r_3=2, r_2=3$ or else $r_1=2, r_2=r_3=3$. We get two graphs with a local antimagic total $3$-coloring as shown in Figure~\ref{fig:C(383)C(365)C(34)}.
\begin{figure}[H]
\centerline{\epsfig{file=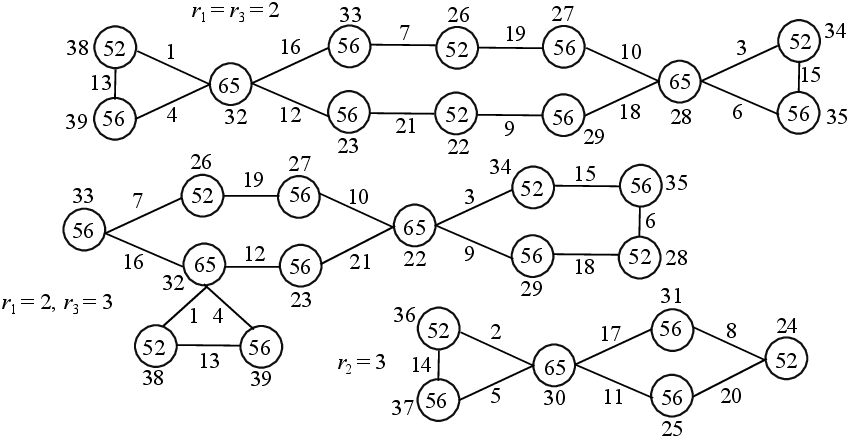, width=9cm}}
\caption{Two 2-component graphs with a common component $C(3,4)$ that admit a local antimagic total $3$-coloring.}\label{fig:C(383)C(365)C(34)}
\end{figure}
\rsq
\end{example}

\ms\nt For each $1 \le i \le \lfloor \frac{k}{2} \rfloor$, the cycle $C_i(4n - 2)$ visits $u_i, w_i, u_{k+1-i}, w_{k+1-i}$ in cyclic order with consecutive segment lengths $2r_i - 1$, $2n - 2r_i$, $2r_{k+1-i} - 1$, and $2n - 2r_{k+1-i}$. Merging $u_i$ with $w_i$ into $z_i$ and merging $u_{k+1-i}$ with $w_{k+1-i}$ into $z_{k+1-i}$ transforms $C_i(4n - 2)$ into a connected component consisting of three pairwise edge-disjoint cycles: an odd cycle of length $2r_i - 1$ attached at $z_i$, an odd cycle of length $2r_{k+1-i} - 1$ attached at $z_{k+1-i}$, and a central cycle of even length $4n - 2r_i - 2r_{k+1-i} \ge 4$ passing through $z_i$ and $z_{k+1-i}$. Any two of these three cycles share at most one vertex ($z_i$ or $z_{k+1-i}$), so this component is a tripartite cactus of $3$ cycles (two odd and one even).

\ms\nt If $k$ is even, $G$ consists of $\frac{k}{2}$ such components, proving~(a). If $k \ge 3$ is odd, there is one remaining cycle $C_{\frac{k+1}{2}}(2n - 1)$ containing $u_{\frac{k+1}{2}}$ and $w_{\frac{k+1}{2}}$ separated by paths of lengths $2r_{\frac{k+1}{2}} - 1$ and $2n - 2r_{\frac{k+1}{2}}$. Merging $u_{\frac{k+1}{2}}$ with $w_{\frac{k+1}{2}}$ yields the one-point union $C\big(2r_{\frac{k+1}{2}} - 1, 2n - 2r_{\frac{k+1}{2}}\big)$, which is a tripartite cactus of $2$ cycles (one odd and one even), proving~(b). In both cases, $G$ is tripartite and Theorem~\ref{thm-G(k,n;m,s)} gives $\chi_{lat}(G) = 3$.
\end{proof}

\ms\nt For $p \in [1, \g]$ ($\g \ge 3$) and $s_p \ge 2$, let $\th_{s_p} = \th(a_{p,1}, a_{p,2}, \ldots, a_{p,s_p})$ denote the \emph{$s_p$-bridge graph} consisting of $s_p$ internally vertex-disjoint paths of lengths $a_{p,1}, a_{p,2}, \ldots, a_{p,s_p} \ge 1$ (with at most one path of length 1) joining two vertices $z_p$ and $z_{p+1}$ (see~\cite{LSNZP}). Denote by $\mathcal{B}^\g(\th_{s_1}, \th_{s_2}, \ldots, \th_{s_\g})$ (or $\mathcal{B}^{\g}(t)$ when $s_p = t$ for all $p$) the family of \emph{generalized bridge graphs} obtained by identifying the end-vertices of $\th_{s_1}, \dots, \th_{s_\g}$ cyclically with $z_{\g+1} = z_1$, so that each hub $z_{p+1}$ has degree $s_p + s_{p+1}$. When $\g = 4$ and $t = 2$, let $\mathcal{B}^4(2)$ denote the subfamily of graphs in which each $2$-bridge $\th_{s_p}$ ($1 \le p \le 4$) is $\th(a_p, b_p)$ with $a_p \ge 3$ odd and $b_p \ge 2$ even, $\th(a_p, a'_p)$ with $a_p, a'_p \ge 3$ odd, or $\th(b_p, b'_p)$ with $b_p, b'_p \ge 2$ even.

\begin{corollary}\label{cor-B4}
For $n \ge 3$ and $r_1, r_2, r_3, r_4 \in [2, n - 1]$, there exist both tripartite graphs $G_1 \in \mathcal{B}^4(2)$ and bipartite graphs $G_2 \in \mathcal{B}^4(2)$, each of order $8n - 8$ and size $8n - 4$, such that $\chi_{lat}(G_1) = 3$ and $2 \le \chi_{lat}(G_2) \le 3$. More generally, for every integer $q \ge 2$, there exist $q$-component disjoint unions $H = \sum_{j=1}^q H_j$ in which each component $H_j \in \{G_1, G_2\}$ has order $8n - 8$ and size $8n - 4$, such that $\chi_{lat}(H) = 3$ whenever at least one component is $G_1$, and $2 \le \chi_{lat}(H) \le 3$ otherwise.
\end{corollary}

\begin{proof}
For $n \ge 3$ and $r_1, r_2, r_3, r_4 \in [2, n - 1]$, consider $G \in \mathcal{G}(4, n; 4, 1)$, which is obtained from $C_1(4n - 2)$ (containing unlabeled vertices $u_1, u_4$) and $C_2(4n - 2)$ (containing unlabeled vertices $u_2, u_3$). Note that $v_{1, 2r_1 - 1}, v_{4, 2r_4 - 1}$ lie on $C_1(4n - 2)$ while $v_{2, 2r_2 - 1}, v_{3, 2r_3 - 1}$ lie on $C_2(4n - 2)$. Since each merged pair below identifies an unlabeled vertex from one cycle with an anchor vertex from the other cycle, the distance condition of Theorem~\ref{thm-G(k,n;m,s)} holds vacuously.

\ms\nt First, merging $\{u_1, v_{2, 2r_2 - 1}\}$, $\{u_2, v_{4, 2r_4 - 1}\}$, $\{u_4, v_{3, 2r_3 - 1}\}$, and $\{u_3, v_{1, 2r_1 - 1}\}$ into $z_1, z_2, z_3, z_4$, respectively, produces a graph $G_1 \in \mathcal{B}^4(2)$ whose four $2$-bridges joining $z_p$ to $z_{p+1}$ ($1 \le p \le 4$, indices modulo $4$) are $\th(2r_2 - 1, 2n - 2r_4)$, $\th(2r_4 - 1, 2n - 2r_3)$, $\th(2r_3 - 1, 2n - 2r_1)$, and $\th(2r_1 - 1, 2n - 2r_2)$. Since each $2$-bridge consists of an odd-length path and an even-length path (forming an odd cycle), $G_1$ is tripartite with $\chi_{lat}(G_1) = 3$.

\ms\nt Second, merging $\{u_1, v_{2, 2r_2 - 1}\}$, $\{u_2, v_{1, 2r_1 - 1}\}$, $\{u_4, v_{3, 2r_3 - 1}\}$, and $\{u_3, v_{4, 2r_4 - 1}\}$ into $z_1, z_2, z_3, z_4$, respectively, produces a graph $G_2 \in \mathcal{B}^4(2)$ whose four $2$-bridges joining $z_p$ to $z_{p+1}$ ($1 \le p \le 4$) are $\th(2r_1 - 1, 2r_2 - 1)$, $\th(2n - 2r_1, 2n - 2r_3)$, $\th(2r_3 - 1, 2r_4 - 1)$, and $\th(2n - 2r_2, 2n - 2r_4)$. Since every cycle in $G_2$ has even length, $G_2$ is bipartite and satisfies $2 \le \chi_{lat}(G_2) \le 3$.

\ms\nt More generally, for any integer $q \ge 2$, consider $G \in \mathcal{G}(4q, n; 4q, 1)$, which consists of $2q$ cycles $C_i(4n - 2)$ containing $\{u_i, u_{4q + 1 - i}\}$ ($1 \le i \le 2q$). For each $j \in [1, q]$, pairing $C_j(4n - 2)$ (with unlabeled vertices $u_j, u_{4q + 1 - j}$) and $C_{2q + 1 - j}(4n - 2)$ (with unlabeled vertices $u_{2q + 1 - j}, u_{2q + j}$) and applying either of the two merging schemes above yields a component $H_j \in \{G_1, G_2\}$. Thus, $H = \sum_{j=1}^q H_j$ has $\chi_{lat}(H) = 3$ whenever at least one $H_j \cong G_1$, and $2 \le \chi_{lat}(H) \le 3$ otherwise.
\end{proof}

\begin{remark}
In both $G_1$ and $G_2$ of Corollary~\ref{cor-B4}, each hub $z_{p+1}$ ($1 \le p \le 4$, indices modulo $4$) is formed by merging an unlabeled vertex with an anchor vertex $v_{i, 2r_i - 1}$ that subdivides a $(2n - 1)$-edge segment between $u_i$ and $u_{5-i}$ into two subpaths of opposite parities---lengths $2r_i - 1$ (odd) and $2n - 2r_i$ (even)---connecting $z_{p+1}$ to $z_p$ and $z_{p+2}$. Consequently, for every three consecutive hubs $z_p, z_{p+1}, z_{p+2}$ in cyclic order $(z_1, z_2, z_3, z_4)$, the two $2$-bridge graphs joining $z_p$ to $z_{p+1}$ and $z_{p+1}$ to $z_{p+2}$ contain a pair of paths (one in each $2$-bridge graph) whose lengths have opposite parities and sum to the odd constant $2n - 1$, while the remaining pair of paths in the two $2$-bridge graphs also have opposite parities and sum to the odd constant $2n-1$.
\end{remark}

\begin{example} Consider $k=8$ (so $q=2$) and $n=3$. Up to isomorphism, $\mathcal B^4(2)$ has only one graph of type $G_1$ and $G_2$ respectively. We give the solution $H=G_1 + G_2$ as shown in Figure~\ref{fig:G1G2}.  
\begin{figure}[H]
\centerline{\epsfig{file=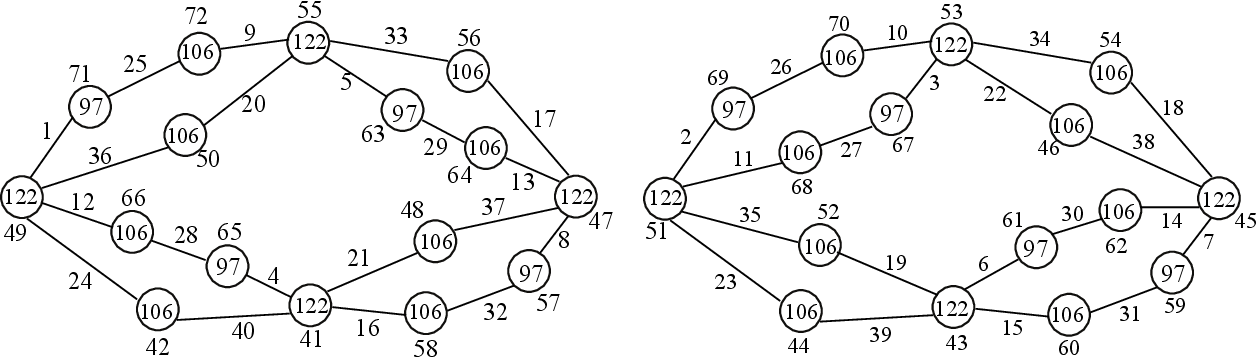, width=12cm}}
\caption{Graph $H=G_1 +G_2$.}\label{fig:G1G2}
\end{figure}\rsq
\end{example}

\begin{theorem}\label{thm-kC(2r-1, 2n-2r)} For $n\ge 4$, odd $k\ge 3$ and each $r\in [2, n-2]$, $\chi_{lat}(kC(2r-1, 2n-2r)) = 3$.
\end{theorem}

\begin{proof} Suppose $k=2t+1\ge 3$ is odd. For each $1\le i\le k$ and $r\in [2, n-2]$, subdivide vertex $v_{i,2r-1}$ (with $h(v_{i,2r-1}) = (4n-2r-1)k+1-2i$) of the $i$-th $P_{2n}$ into two new vertices, denoted $v'_{i,2r-1}$ and $v''_{i,2r-1}$, to get two distinct paths $P^i_{2r} = v_{i,0}v_{i,1}\cdots v'_{i,2r-1}$ and $P^i_{2n-2r+1} = v''_{i,2r-1}v_{i,2r}\cdots v_{i,2n-1}$.   Keep all the $k$ labels of $v_{i,2r-1}$ that form an arithmetic sequence with common difference $d=2$, namely $A=\{(4n-3)k-2rk-1+2i\}^k_{i=1}$.

\ms\nt Now, merge the vertices in $\{v_{i,0}, v'_{i,2r-1} \mid 1\le i\le k\}$ to get $kC_{2r-1}$ such that the $i$-th $C_{2r-1}$ has an unlabeled vertex, denoted $v_{i}$, with incident edges $e_{i,1}$ (label $i$) and $e_{i,2r-1}$ (label $(r-1)k+i$) that sum to $(r-1)k+2i, 1\le i\le k$ (respectively, in $\{v''_{i,2r-1}, v_{i,2n-1} \mid 1\le i\le k\}$ to get $kC_{2n-2r}$ such that the $i$-th $C_{2n-2r}$ has an unlabeled vertex,  denoted $y_{i}$, with incident edges $e_{i,2r}$ (label $nk+(r-1)k+i$) and $e_{i,2n-1}$ (label $(n-1)k+i$) that sum to $(2n+r-2)k+2i, 1\le i\le k$). We now have two arithmetic sequences $B = \{(r-1)k+2i\}^k_{i=1}$ and $C=\{(2n+r-2)k+2i\}^k_{i=1}$ both with common difference $d=2$. 

\ms\nt By Lemma~\ref{lem-const}, we can partition $A$, $B$, and $C$ into $k$ triples, each consisting of one vertex label from $A$, one incident edge-label sum of $v_i \in V(kC_{2r-1})$ from $B$, and one incident edge-label sum of $y_j \in V(kC_{2n-2r})$ from $C$, such that every triple has constant sum
\[
\bigl[(4n - 3)k - 2rk + 1\bigr] + \bigl[(r - 1)k + 2\bigr] + \bigl[(2n + r - 2)k + 2\bigr] + 6t = (6n - 3)k + 2.
\]
For each of the $k$ triples, merge the corresponding vertices $v_i$ and $y_j$ into a single degree-$4$ vertex $z$ and assign it the corresponding vertex label from $A$. This yields the $k$-component tripartite graph $kC(2r - 1, 2n - 2r)$ admitting a bijective total labeling from $V(kC(2r - 1, 2n - 2r)) \cup E(kC(2r - 1, 2n - 2r))$ to $[1, (4n - 3)k]$ in which every two adjacent degree-$2$ vertices have distinct weights $(5n - 3)k + 1$ and $(5n - 2)k + 2$, and every degree-$4$ vertex has weight $(6n - 3)k + 2$. Since all three weights are mutually distinct, we have $3 = \chi(kC(2r - 1, 2n - 2r)) \le \chi_{lat}(kC(2r - 1, 2n - 2r)) \le 3$. The theorem holds.
\end{proof}

\begin{example} Consider $k=3, n=5$ so that $t=1, r=2,3$. The graphs $3C(3,6)$ and $3C(5,4)$ with a required local antimagic total 3-coloring are given in Figure~\ref{fig:3C(3,6)(5,4)}. 
\begin{figure}[H]
\centerline{\epsfig{file=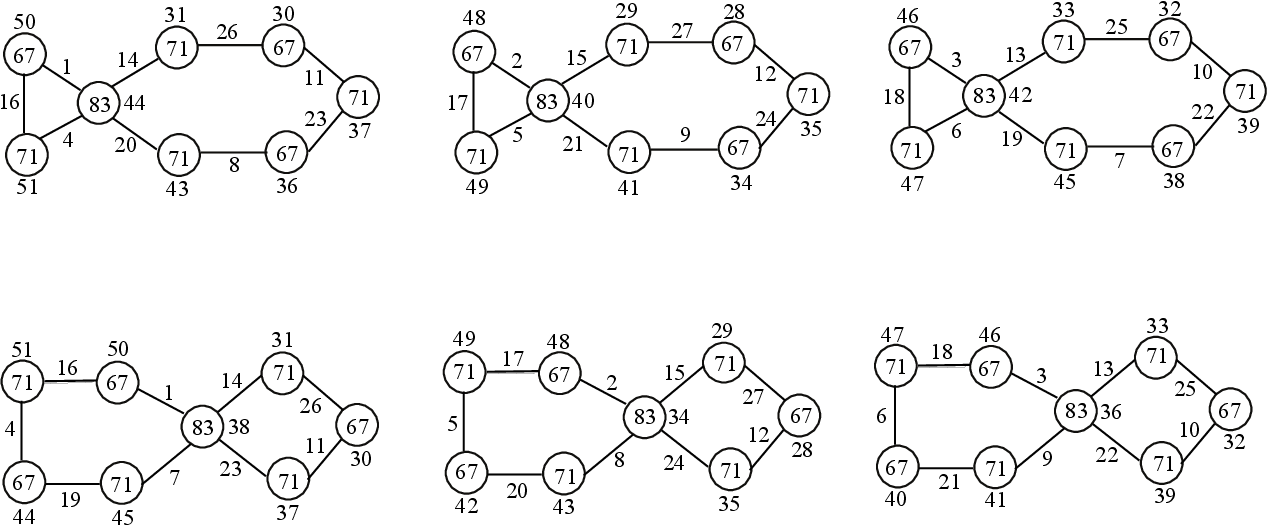, width=12cm}}
\caption{Graphs $3C(3,6)$ and $3C(5,4)$.}\label{fig:3C(3,6)(5,4)}
\end{figure}
\rsq
\end{example}

%{\bf New theorem here.}
\begin{theorem}\label{thm-G(k,n;r)}
For integers $k = 2t + 1 \ge 3$, $n \ge 3$, and $r \in [2, n - 1]$, there exists a non-empty family $\mathcal{G}(k, n; r)$ of $1$-connected $(k + 1)$-cyclic tripartite graphs  of order $2(n - 1)k$ and size $(2n - 1)k$, having $(2n - 3)k$ vertices of degree $2$ and $k$ vertices of degree $4$, such that $\chi_{lat}(G) = 3$ for every $G \in \mathcal{G}(k, n; r)$.
\end{theorem}

\begin{proof}
Suppose $k = 2t + 1 \ge 3$ is odd. Consider $kP_{2n}$ for $n \ge 3$ with the initial labeling $h$ using integers in $[1, (4n - 3)k]$. For each $i \in [1, k]$ and $r \in [2, n - 1]$, subdivide vertex $v_{i,2r-1}$ (with $h(v_{i,2r-1}) = (4n - 2r - 1)k + 1 - 2i$) of the $i$-th $P_{2n}$ into two new vertices, denoted $v'_{i,2r-1}$ and $v''_{i,2r-1}$, to obtain two paths $P^i_{2r} = v_{i,0}v_{i,1}\cdots v'_{i,2r-1}$ of length $2r - 1$ and $P^i_{2n-2r+1} = v''_{i,2r-1}v_{i,2r}\cdots v_{i,2n-1}$ of length $2n - 2r$. Leave $v'_{i,2r-1}$ and $v''_{i,2r-1}$ unlabeled and let
\[
U = \{(4n - 2r - 1)k + 1 - 2i \mid 1 \le i \le k\} = \{(4n - 2r - 3)k - 1 + 2i \mid 1 \le i \le k\}.
\]

\nt For $1 \le i \le t$, merge vertices in $\{v_{i,0}, v'_{t+1-i,2r-1}\}$ into a new unlabeled vertex, denoted $v_i$. For $1 \le i \le t + 1$, merge vertices in $\{v_{t+i,0}, v'_{2t+2-i,2r-1}\}$ into a new unlabeled vertex, denoted $v_{t+i}$. Let $V_1 = \{v_i \mid 1 \le i \le t\}$ and $V_2 = \{v_{t+i} \mid 1 \le i \le t + 1\}$. If $t$ is odd, we obtain $\frac{t-1}{2}$ copies of $C_{4r-2}$ with two unlabeled vertices each and a copy of $C_{2r-1}$ with one unlabeled vertex such that every vertex $v_i \in V_1$ ($1 \le i \le t$) has incident edge labels sum $i + (r - 1)k + t + 1 - i = (r - 1)k + t + 1$. Moreover, we obtain $\frac{t+1}{2}$ copies of $C_{4r-2}$ with two unlabeled vertices each such that every vertex $v_{t+i} \in V_2$ ($1 \le i \le t + 1$) has incident edge labels sum $(t + i) + (r - 1)k + 2t + 2 - i = (r - 1)k + 3t + 2$. If $t$ is even, we obtain $\frac{t}{2}$ copies of $C_{4r-2}$ with two unlabeled vertices each such that every vertex $v_i \in V_1$ ($1 \le i \le t$) has incident edge labels sum $(r - 1)k + t + 1$. Moreover, we obtain $\frac{t}{2}$ copies of $C_{4r-2}$ with two unlabeled vertices each and a copy of $C_{2r-1}$ with one unlabeled vertex such that every vertex $v_{t+i} \in V_2$ ($1 \le i \le t + 1$) has incident edge labels sum $(r - 1)k + 3t + 2$.

\ms\nt Note that for each $P^i_{2n-2r+1}$, $v''_{i,2r-1}$ is incident to edge label $(n + r - 1)k + i$ and $v_{i,2n-1}$ is incident to edge label $(n - 1)k + i$. By Lemma~1.6, we can merge the vertices in $\{v''_{i,2r-1}, v_{t+i,2n-1}\}$ to get vertex $y_i$ ($1 \le i \le t + 1$), and in $\{v''_{t+1+i,2r-1}, v_{i,2n-1}\}$ to get vertex $y_{t+1+i}$ ($1 \le i \le t$). In cyclic order $Y = (y_1, y_{t+2}, y_2, y_{t+3}, \ldots, y_t, y_{2t+1}, y_{t+1})$, these merges produce a single cycle $C_{(2n-2r)k}$ in which consecutive vertices of $Y$ are at distance $2n - 2r \ge 2$. Moreover, for vertices in $Y_1 = \{y_i \mid 1 \le i \le t + 1\}$ and $Y_2 = \{y_{t+1+i} \mid 1 \le i \le t\}$, their incident edge label sums are $(2n + r - 2)k + t + 2i$ and $(2n + r - 2)k + t + 1 + 2i$, respectively.

\ms\nt Now, merge vertices in $V_1$ and $Y_2$ bijectively to get new degree $4$ vertices, denoted $z_i$ ($1 \le i \le t$), with incident edge label sum $(r - 1)k + t + 1 + (2n + r - 2)k + t + 1 + 2i = (2n + 2r - 3)k + 2t + 2 + 2i$. Next, merge vertices in $V_2$ and $Y_1$ bijectively to get new degree-$4$ vertices, denoted $z_{t+i}$ ($1 \le i \le t + 1$), with incident edge label sum $(r - 1)k + 3t + 2 + (2n + r - 2)k + t + 2i = (2n + 2r - 3)k + 4t + 2 + 2i$. Thus, each $z_i$ ($1 \le i \le 2t + 1$) has incident edge label sum $(2n + 2r - 3)k + 2t + 2 + 2i$. Finally, assign $h(z_i) = (4n - 2r - 1)k + 1 - 2i$ for $1 \le i \le 2t + 1$, so that each $z_i$ has induced weight
\[
w(z_i) = [(2n + 2r - 3)k + 2t + 2 + 2i] + [(4n - 2r - 1)k + 1 - 2i] = (6n - 4)k + 2t + 3 = (6n - 3)k + 2,
\]
while every two adjacent degree $2$ vertices have weights $W_1$ and $W_2$ alternately. 

\ms\nt Let $\mathcal{G}(k, n; r)$ be the family of all non-isomorphic graphs obtained in this manner. Since $r \in [2, n - 1]$ and $k \ge 3$, every cycle in $tC_{4r-2} + C_{2r-1}$ has length at least $2r - 1 \ge 3$, any two $v$-vertices in the same $C_{4r-2}$ are at distance $2r - 1 \ge 3$, and consecutive $y$-vertices on $C_{(2n-2r)k}$ are at distance $2n - 2r \ge 2$. Hence, no loops or multiple edges are formed, so every $G \in \mathcal{G}(k, n; r)$ is simple. Furthermore, $G$ is $1$-connected because each of the $t$ copies of $C_{4r-2}$ and the single copy of $C_{2r-1}$ is attached to $C_{(2n-2r)k}$ at its $v$-vertices, with the vertex shared between $C_{2r-1}$ and $C_{(2n-2r)k}$ acting as a cut-vertex. Since $W_1 < W_2 < (6n - 3)k + 2$, $h$ induces a local antimagic total $3$-coloring (and hence a proper vertex 3-coloring) of $G$, giving $\chi(G) \le \chi_{lat}(G) \le 3$. Moreover, since $G$ contains the induced odd cycle $C_{2r-1}$, it is non-bipartite, so $\chi(G)\ge 3$. Therefore, $3 = \chi(G) \le \chi_{lat}(G) \le 3$. The theorem holds.
\end{proof}

\begin{example} Note that, up to isomorphism, $\mathcal G(3,n;r)$ is a singleton for each possible $(n,r)$. Consider $k=5, n=3$ so that $r=2$. We get $2C_6+C_3+C_{10}$ after the first merging process as shown in Figure~\ref{fig:2C6C3C10}. Up to isomorphism, we can  merge vertices in $\{v_1,y_4\}$, $\{v_2,y_5\}$, $\{v_3,y_1\}$, $\{v_4,y_2\}$, $\{v_5,y_3\}$ or in $\{v_1,y_4\}$, $\{v_2,y_5\}$, $\{v_3,y_2\}$, $\{v_4,y_3\}$, $\{v_5, y_1\}$ to get the two distinct graphs in $\mathcal G(5,3;2)$ as shown in Figure~\ref{fig:G(532)}.   

\begin{figure}[H]
\centerline{\epsfig{file=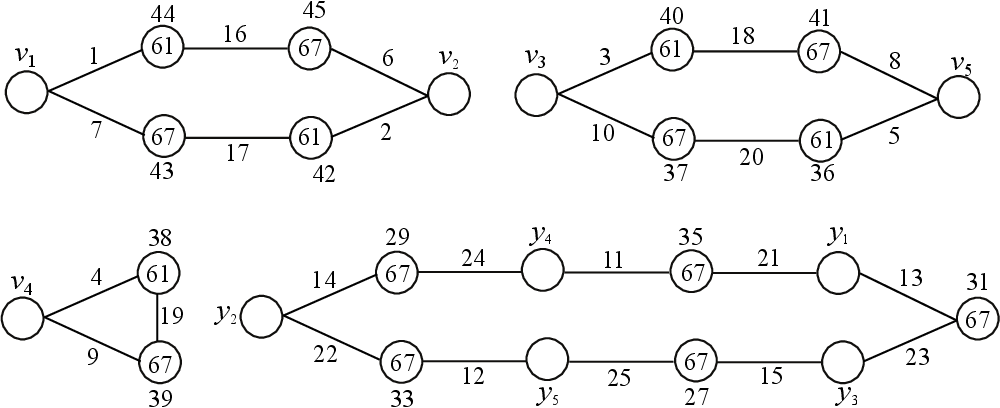, width=9cm}}
\caption{Graphs $2C_6 +C_3+C_{10}$ with the given initial labeling after first merging.}\label{fig:2C6C3C10}
\end{figure}
\begin{figure}[H]
\centerline{\epsfig{file=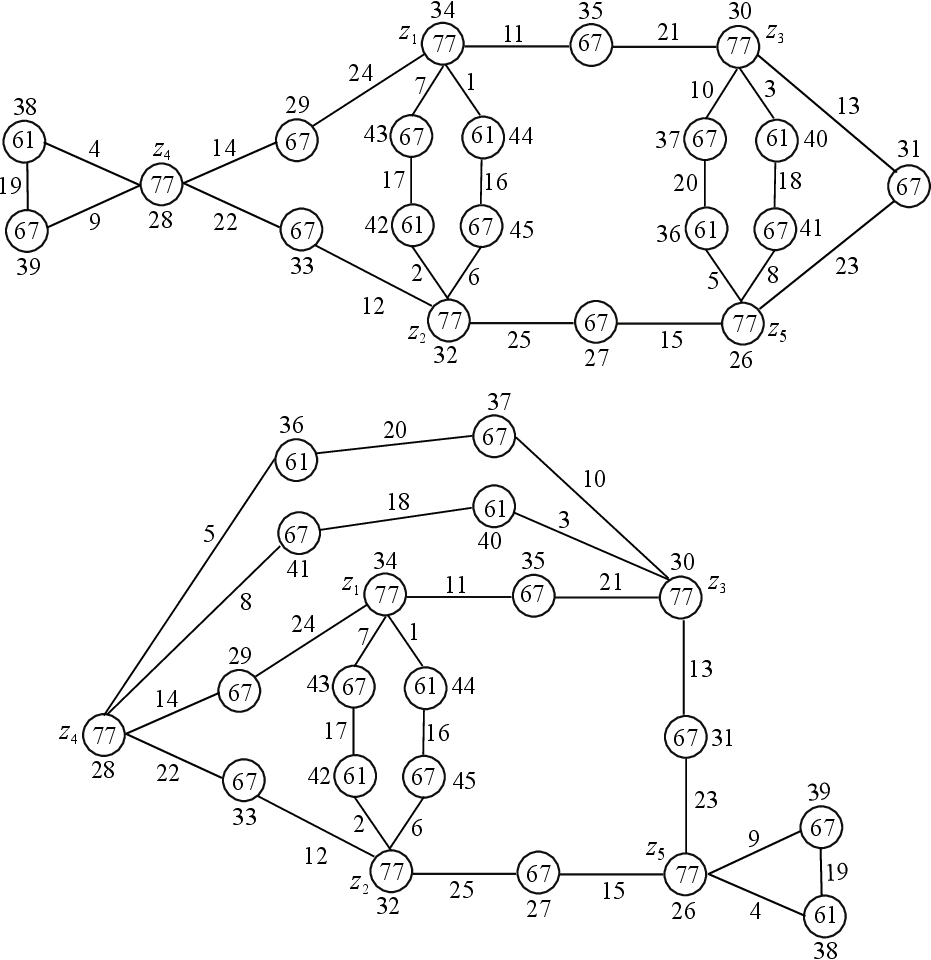, width=8cm}}
\caption{The two graphs in $\mathcal G(5,3;2)$.}\label{fig:G(532)}
\end{figure}
\rsq
\end{example}

\begin{theorem}\label{thm-join}
If $G$ is any tripartite graph constructed in this section, then $\chi_{la}(G \vee K_1) = 4$.
\end{theorem}

\begin{proof}
By Theorems~\ref{thm-G(k,n)}, \ref{thm-G(k,n;m,s)}, \ref{thm-kC(2r-1, 2n-2r)}, and~\ref{thm-G(k,n;r)}, every such graph $G$ of order $p$ and size $q$ satisfies $\chi_{lat}(G) = 3$, and the constructed local antimagic total $3$-coloring $\phi : V(G) \cup E(G) \to [1, p + q]$ assigns the smallest $q$ integers $[1, q]$ to $E(G)$ and the largest $p$ integers $[q + 1, p + q]$ to $V(G)$, inducing three distinct vertex weights $W_1, W_2, W_3$.

\ms\nt Observe that in every case, $n \ge 2$, $k \ge 3$, and the size is $q = (2n - 1)k$ (noting that $2(2n - 1)(2t + 1) = (2n - 1)k$ in Theorem~\ref{thm-G(k,n)}). Moreover, the order $p$ satisfies $p \ge 2(n - 1)k \ge 6$ in all cases, since $p = (2n - \frac{3}{2})k > 2(n - 1)k$ in Theorem~\ref{thm-G(k,n)}, and $p = 2(n - 1)k$ in Theorems~\ref{thm-G(k,n;m,s)}, \ref{thm-kC(2r-1, 2n-2r)}, and~\ref{thm-G(k,n;r)}. Substituting $q = (2n - 1)k$ and the lower bound $p \ge 2(n - 1)k$ into the sum of the $p$ largest labels $[q + 1, p + q]$ gives
\begin{align*}
\sum_{v\in V(G)} \phi(v) = \sum_{j=q+1}^{p+q} j 
&= pq + \frac{p(p + 1)}{2} \\
&\geq 2(n - 1)k \cdot (2n - 1)k + \frac{2(n - 1)k\big(2(n - 1)k + 1\big)}{2} \\
&= (6n^2 - 10n + 4)k^2 + (n - 1)k.
\end{align*}
%\[\sum_{v \in V(G)} \phi(v) = \sum_{j = q + 1}^{p + q} j = pq + \frac{p(p + 1)}{2} \ge 2(n - 1)k \cdot (2n - 1)k + \frac{2(n - 1)k(2(n - 1)k + 1)}{2} = (6n^2 - 10n + 4)k^2 + (n - 1)k.\]
Meanwhile, in all cases $W_1 = (5n - 3)k + 1$, $W_2 = (5n - 2)k + 2$, and
\[
W_3 \le s(nk + 1) + (5n - 3)k + 1 \le nk^2 + (5n - 2)k + 1
\]
(attained in Theorem~\ref{thm-G(k,n;m,s)} when $s = k$, i.e., Corollary~\ref{cor-ms=1k}), so $\max\{W_1, W_2, W_3\} \le nk^2 + (5n - 2)k + 1$. Using $k^2 \ge 3k$ (since $k \ge 3$) and $n \ge 2$, we obtain
\begin{align*}
\sum_{v\in V(G)} \phi(v) - \max\{W_1, W_2, W_3\} 
&\geq \big[(6n^2 - 10n + 4)k^2 + (n - 1)k\big] - \big[nk^2 + (5n - 2)k + 1\big] \\
&= (6n^2 - 11n + 4)k^2 - (4n - 1)k - 1 \\
&\geq (18n^2 - 37n + 13)k - 1 \\
&= \big((18n - 1)(n - 2) + 11\big)k - 1 \geq 32 > 0.
\end{align*}
%\[\sum_{v \in V(G)} \phi(v) - \max\{W_1, W_2, W_3\} \ge [(6n^2 - 10n + 4)k^2 + (n - 1)k] - [nk^2 + (5n - 2)k + 1] = (6n^2 - 11n + 4)k^2 - (4n - 1)k - 1 \ge (18n^2 - 37n + 13)k - 1 = ((18n - 1)(n - 2) + 11)k - 1 \ge 32 > 0.\]
Therefore, $\sum_{v \in V(G)} \phi(v) > \max\{W_1, W_2, W_3\}$, so $\sum_{v \in V(G)} \phi(v) \ne w_\phi(u)$ for every $u \in V(G)$. By Theorem~\ref{thm-GVK1}(b), we conclude that $\chi_{la}(G \vee K_1) = \chi_{lat}(G) + 1 = 4$.
\end{proof}

\begin{corollary}\label{cor-edge-del}
Let $G$ be any tripartite graph obtained in this section. If $H = G - e$ is the graph obtained by deleting the edge $e$ of label~$1$, then $\chi_{lat}(H) = 3$ and $\chi_{la}(H \vee K_1) = 4$.
\end{corollary}

\begin{proof}
In Theorems~\ref{thm-G(k,n)}, \ref{thm-G(k,n;m,s)}, \ref{thm-kC(2r-1, 2n-2r)}, and~\ref{thm-G(k,n;r)}, the local antimagic total $3$-coloring $h$ partitions $V(G)$ into three independent color classes $V_1, V_2, V_3$ of constant weights $W_1 = (5n - 3)k + 1$, $W_2 = (5n - 2)k + 2$, and $W_3$, with constant degrees $d_1 = 2$, $d_2 = 2$, and $d_3 \in \{4, 2s + 2\}$, respectively. Since $W_3 - d_3 > (5n - 2)k = W_2 - d_2 > (5n - 3)k - 1 = W_1 - d_1$ in all cases, $G$ satisfies conditions~(i) and~(ii) of Theorem~\ref{thm-G-e}. By Theorem~\ref{thm-G-e}, $H = G - e$ admits a local antimagic total $3$-coloring $h'(x) = h(x) - 1$ for all $x \in V(H) \cup E(H)$ with induced vertex weights $W_a - d_a$ ($1 \le a \le 3$), so $\chi(H) \le \chi_{lat}(H) \le 3$.

\ms\nt We next verify that every tripartite graph $G$ in this section contains at least two edge-disjoint odd cycles, so that $H = G - e$ remains non-bipartite:
\begin{itemize}
\item In Theorem~\ref{thm-G(k,n)}, recall that before merging $\{v_i \mid 1 \le i \le 2t + 1\}$ with $\{y_{i'} \mid 1 \le i' \le 2t + 1\}$, the intermediate graph $tC_{8n-4} + C_{4n-2}$ is decomposed into $2(2t + 1)$ internally vertex-disjoint paths of odd length $2n - 1$, each joining a vertex in $\{v_1, \dots, v_{2t+1}\}$ to a vertex in $\{y_1, \dots, y_{2t+1}\}$ (with two paths incident to each $v_i$ and two to each $y_{i'}$). After bijectively merging $\{v_i, y_{i'}\} \to z_i$ ($1 \le i \le 2t + 1$), these $2(2t + 1)$ paths become $2(2t + 1)$ edge-disjoint $(2n - 1)$-edge segments whose endpoints all belong to $\{z_1, \dots, z_{2t+1}\}$ and whose internal vertices all have degree~$2$ in $G$. Consequently, every cycle in $G$ is a concatenation of some number $\ell \ge 1$ of these $(2n - 1)$-edge segments at hubs in $\{z_1, \dots, z_{2t+1}\}$, so its length is $\ell(2n - 1)$, which is odd if and only if $\ell$ is odd. Since every vertex of $G$ has even degree ($2$ or $4$), $E(G)$ partitions into edge-disjoint cycles $C_1, C_2, \dots, C_r$. Because $G$ is non-bipartite by Theorem~\ref{thm-G(k,n)}, at least one cycle in this decomposition, say $C_1$, is odd and thus uses an odd number $\ell_1$ of $(2n - 1)$-edge segments. Since $\sum_{j=1}^r \ell_j = 2(2t + 1)$ is even and $\ell_1$ is odd, $\sum_{j=2}^r \ell_j = 2(2t + 1) - \ell_1$ is also odd, so at least one cycle $C_j$ ($j \ge 2$) uses an odd number $\ell_j$ of segments and is an odd cycle edge-disjoint from $C_1$.

\item In Theorem~\ref{thm-G(k,n;m,s)}, if $k$ is odd, then the $2n - 1$ edges of $C_{\frac{k+1}{2}}(2n - 1)$ form a closed walk of odd length $2n - 1$ in $G$ (hence containing an odd cycle) that is edge-disjoint from the remaining $\frac{k-1}{2}$ cycles $C_i(4n - 2)$; since $k \ge 3$, those remaining cycles contain at least one odd cycle as well (because the total number of odd-length $(2n - 1)$-segments among them is $k - 1 \ge 2$, which is even, while any odd cycle uses an odd number of such segments). If $k$ is even and $G$ is non-bipartite, then $E(G)$ partitions into edge-disjoint cycles around the $m$ hubs of even degree $2s + 2$, and since the total number of odd-length $(2n - 1)$-segments between $u_i$ and $u_{k+1-i}$ is $k$ (even) while any odd cycle uses an odd number of such segments, the remaining edge-disjoint cycles must contain at least one additional odd cycle.

\item In Theorem~\ref{thm-kC(2r-1, 2n-2r)}, $G$ explicitly contains $k \ge 3$ edge-disjoint odd cycles of length $2r - 1$.

\item In Theorem~\ref{thm-G(k,n;r)}, $G$ contains the odd cycle $C_{2r-1}$ together with at least one copy of $C_{4r-2}$ attached to the even cycle $C_{(2n-2r)k}$ at two vertices at odd distance $2r - 1$ on $C_{4r-2}$ and even distance on $C_{(2n-2r)k}$, yielding a second odd cycle edge-disjoint from $C_{2r-1}$.
\end{itemize}
Thus, $G$ always contains at least two edge-disjoint odd cycles, so $H = G - e$ retains at least one odd cycle and satisfies $3 \le \chi(H) \le \chi_{lat}(H) \le 3$. Hence, $\chi_{lat}(H) = 3$, and $h'$ is a local antimagic total $3$-coloring of $H$.

\ms\nt We now verify the hypothesis of Theorem~\ref{thm-GVK1}(b) for $H$. Since $p = |V(H)| = |V(G)| \le (2n - \frac{3}{2})k < 2nk$ and $d_a \ge 2$ for each $a \in \{1, 2, 3\}$, we have $\sum_{v \in V(H)} h'(v) = \sum_{v \in V(G)} h(v) - p > \sum_{v \in V(G)} h(v) - 2nk$ and $\max_{1 \le a \le 3}(W_a - d_a) \le \max\{W_1, W_2, W_3\} - 2$. Using the bound $\sum_{v \in V(G)} h(v) - \max\{W_1, W_2, W_3\} \ge (6n^2 - 11n + 4)k^2 - (4n - 1)k - 1$ from the proof of Theorem~\ref{thm-join}, together with $k^2 \ge 3k$ ($k \ge 3$) and $n \ge 2$, we obtain
\begin{align*}
\sum_{v\in V(H)} h'(v) - \max_{1 \leq a \leq 3}(W_a - d_a) 
&> \left(\sum_{v\in V(G)} h(v) - \max\{W_1, W_2, W_3\}\right) - 2nk + 2 \\
&\geq \big[(6n^2 - 11n + 4)k^2 - (4n - 1)k - 1\big] - 2nk + 2 \\
&= (6n^2 - 11n + 4)k^2 - (6n - 1)k + 1 \\
&\geq (18n^2 - 39n + 13)k + 1 \\
&= \big((18n - 3)(n - 2) + 7\big)k + 1 \geq 22 > 0.
\end{align*}
%\[\sum_{v \in V(H)} h'(v) - \max_{1 \le a \le 3}(W_a - d_a) > \left(\sum_{v \in V(G)} h(v) - \max\{W_1, W_2, W_3\}\right) - 2nk + 2 \ge [(6n^2 - 11n + 4)k^2 - (4n - 1)k - 1] - 2nk + 2 = (6n^2 - 11n + 4)k^2 - (6n - 1)k + 1 \ge (18n^2 - 39n + 13)k + 1 = ((18n - 3)(n - 2) + 7)k + 1 \ge 22 > 0.\]
Hence, $\sum_{v \in V(H)} h'(v) > \max_{1 \le a \le 3}(W_a - d_a)$, so $\sum_{v \in V(H)} h'(v) \ne w_{h'}(u)$ for every $u \in V(H)$. By Theorem~\ref{thm-GVK1}(b), we conclude that $\chi_{la}(H \vee K_1) = \chi_{lat}(H) + 1 = 4$.
\end{proof}

\section{Conclusions and Open Problems}

In this paper, we used a partial initial labeling on disjoint copies of $P_{2n}$ together with vertex-subdivision and merging operations to construct several infinite families of connected and disconnected even graphs (whose components are all Eulerian) having local antimagic total chromatic number~$3$ (and at most~$3$ in the bipartite cases). In particular, these include infinite families of $(k+1)$-cyclic tripartite graphs (Theorems~\ref{thm-G(k,n;m,s)} for odd $k$ and~\ref{thm-G(k,n;r)}), (disconnected) one-point unions of cycles (Corollaries~\ref{cor-ms=1k}, \ref{cor-ks-even} and Theorem~\ref{thm-kC(2r-1, 2n-2r)}), cactus graphs (Corollary~\ref{cor-cactus}), and generalized bridge graphs (Corollary~\ref{cor-B4}). Furthermore, in Theorem~\ref{thm-join} and Corollary~\ref{cor-edge-del}, we applied Theorems~\ref{thm-GVK1}(b) and~\ref{thm-G-e} to show that for every tripartite graph $G$ constructed in Section~2, the join $G \vee K_1$ satisfies $\chi_{la}(G \vee K_1) = 4$, and deleting the edge $e$ of label~$1$ yields a graph $H = G - e$ with $\chi_{lat}(H) = 3$ and $\chi_{la}(H \vee K_1) = 4$.

\ms\nt Several natural open problems and a conjecture arise directly from our constructions and bounds. First, in Theorem~\ref{thm-G(k,n;m,s)} (including Corollary~\ref{cor-B4}), every non-bipartite graph in $\mathcal{G}(k, n; m, s)$ has $\chi_{lat}(G) = 3$, whereas any bipartite graph $G$ in this family satisfies $2 \le \chi_{lat}(G) \le 3$. More generally, necessary and sufficient conditions for $\chi_{la}(G) = 2$ have been established for connected bipartite graphs in which all vertices have degree~$2$ except for one vertex~\cite[Theorem 2.4]{Lau+S+N}, two vertices (specifically, bridge graphs)~\cite{LSNZP}, or three vertices~\cite{Lau+Shiu-2partchila2} of degree at least~$3$. This motivates the analogous problem for $\chi_{lat}(G) = 2$:

\begin{problem}
Determine necessary and sufficient conditions for a (connected or disconnected) bipartite graph $G$ to satisfy $\chi_{lat}(G) = 2$, particularly for the bipartite graphs in $\mathcal{G}(k, n; m, s)$ (Theorem~\ref{thm-G(k,n;m,s)}) and Corollary~\ref{cor-B4}, as well as for the families of bipartite graphs studied in~\cite{Lau+Shiu-2partchila2,LSNZP,Lau+S+N}.
\end{problem}

\nt Second, Corollaries~\ref{cor-ms=1k}, \ref{cor-ks-even} and Theorem~\ref{thm-kC(2r-1, 2n-2r)} provide infinite families of (disconnected) one-point unions of cycles with $\chi_{lat}(G) = 3$. On the other hand, in~\cite[Theorem 2.4]{Lau+S+N} and~\cite{Lau+Shiu-OUCchila2}, the authors determined the local antimagic chromatic number of one-point unions of cycles and completely characterized disconnected one-point unions of cycles with at most three components having $\chi_{la}(G) = 2$.

\begin{problem}
Determine the local antimagic total chromatic number of (disconnected) one-point unions of cycles. In particular, characterize those with $\chi_{lat}(G) = 3$ as well as those with at most three components satisfying $\chi_{lat}(G) = 2$.
\end{problem}

\nt Third, Corollary~\ref{cor-B4} provides (disconnected) tripartite graphs in $\mathcal{B}^4(2)$ with $\chi_{lat}(G)=3$. 

\begin{problem}
Determine exact $\chi_{lat}(G)$ for graphs $G\in \mathcal{B}^4(2)$ not covered by Corollary~\ref{cor-B4}. More generally, characterize those with $\chi_{lat}(G) = 3$ for $G\in \mathcal{B}^\g(\th_{s_1}, \ldots, \th_{s_\g})$.
\end{problem}

\nt Fourth, since every graph constructed in Section~2 is an even graph (so every component is Eulerian), we also pose the following problem.

\begin{problem}
Determine necessary or sufficient conditions for Eulerian graphs (or even graphs) $G$ to have $\chi_{lat}(G) = 2, 3$.
\end{problem}

\nt Finally, motivated by our constructions of disconnected tripartite graphs in Theorems~\ref{thm-G(k,n)}, \ref{thm-G(k,n;m,s)}, and~\ref{thm-kC(2r-1, 2n-2r)} and Corollaries~\ref{cor-ks-even}, \ref{cor-cactus}, and~\ref{cor-B4}, we propose the following conjecture for disconnected $t$-partite graphs, which serves as a disconnected counterpart to~\cite[Conjecture 3.1]{Lau-JCMCC}.

\begin{conjecture}
For every integer $t \ge 2$, every integer $c \ge 2$, and every integer $\mu \ge c$, there exist infinitely many $c$-component $t$-partite graphs $G$ with cyclomatic number $\mu$ (that is, $|E(G)| - |V(G)| + c = \mu$) such that $\chi_{lat}(G) = t$.
\end{conjecture}

\begin{remark}
In Conjecture~3.1, the condition $\mu \ge c$ ensures that every component contains at least one cycle (so that the number of components $c$ cannot be trivially inflated by taking disjoint unions with acyclic components such as isolated vertices or paths).
\end{remark}

\nt We end this paper with the following question.

\begin{question}
For which graphs $G \not\cong P_{2n}$ ($n \ge 2$) can one determine $\chi_{lat}(H)$ when $H$ is obtained by applying the above cut-and-merge method, or a similar construction, to $kG$ ($k \ge 2$)?
\end{question}

%\section*{Acknowledgments}
%The author is grateful to the anonymous referee for carefully reading the manuscript and providing valuable comments and corrections that significantly improved the accuracy and presentation of this paper.

\section*{Declarations}
\noindent\textbf{Funding:} The author received no financial support for the research, authorship, or publication of this article.

\noindent\textbf{Conflict of Interest:} The author declares no conflict of interest.

\noindent\textbf{Use of AI-Assisted Technologies:} During the preparation of this manuscript, the author used Google Gemini for suggestions in structuring parts of the proofs of Theorem~\ref{thm-G(k,n)}, ~\ref{thm-G(k,n;m,s)}(b), Theorem~\ref{thm-join}, and Corollary~\ref{cor-edge-del}, and for language polishing. After using this tool, the author independently verified all mathematical derivations and takes full responsibility for the content of the publication.

\end{document}